\documentclass[hidelinks]{siamart251216}
\usepackage{amssymb}
\usepackage{algorithmic}
\usepackage{graphicx}
\usepackage{multirow}
\usepackage{booktabs}
\usepackage{capt-of}
\newsiamremark{remark}{Remark}
\DeclareMathOperator*{\minimize}{minimize}

\title{Accelerating Convergence of ADMM for Quadratic Programming through Per-Constraint Penalty
  Adaptation}
\author{Alberto Zaupa\thanks{Division of Decision and Control Systems, KTH Royal Institute of Technology, Stockholm, Sweden (\email{zaupa@kth.se}, \email{mikaelj@kth.se}).}
\and Mikael Johansson\footnotemark[1]}
\headers{Per-Constraint Penalty Adaptation for ADMM}{A. Zaupa and M. Johansson}

\begin{document}

\maketitle
\begin{abstract}
The convergence speed of the Alternating Direction Method of Multipliers (ADMM)
is sensitive to the penalty matrix $\rho$ that weights constraint violations in
the augmented Lagrangian. Schemes that adapt $\rho$ online are widely used and
known to converge, but existing analyses do not explain why they accelerate
ADMM, even though speedups are routinely observed in practice. Moreover, with a
single scalar penalty, even the optimal selection strategy cannot guarantee a convergence factor
lower than $1/2$ for a strongly convex quadratic program, and this bound worsens as the problem becomes
ill-conditioned. We show that this ceiling comes from treating every constraint
alike, and that it can be overcome by a class of \textit{active set aware} rules that
adapt each diagonal entry of $\rho$ separately, raising the penalty on
constraints the iterates push against and lowering it on the rest. Such update
rules decouple the two terms that bound the convergence rate, and a
subset of them attains a rate that can be made arbitrarily small. The
analysis rests on a finite-time active set identification result. As a
byproduct, we give a global convergence analysis for $\rho$-adaptive ADMM that
applies equally to standard scalar schemes. On optimal control benchmarks the
predicted sharp convergence is observed, and on the Maros--M\'{e}sz\'{a}ros set
the method is competitive with state-of-the-art quadratic programming solvers in terms of performance
and reliability, also on problems that violate our theoretical assumptions.
\end{abstract}
\section{Introduction}
The Alternating Direction Method of Multipliers (ADMM) is a popular convex optimization algorithm that has been widely adopted across a variety of fields, including Signal and Image Processing, Statistical Learning, and Model Predictive Control (MPC)~\cite{splitting_methods_signal_processing, admm_boyd, osqp}. Its popularity stems largely from its simplicity and its ability to exploit problem structure. However, when solving more challenging problems, achieving good convergence speed depends critically on the choice of algorithmic parameters~\cite{optimal_rho}. The most influential of these is the diagonal matrix $\rho$, which penalizes constraint violations in the augmented Lagrangian. Since choosing such parameters optimally is often impractical, several heuristic strategies have been proposed to adapt $\rho$ during the execution of the algorithm, typically by scaling it by a common factor~\cite{admm_boyd, sra}. Although convergence results for $\rho$-adaptive ADMM have been established~\cite{adaptive_admm_convergence}, they do not explain how $\rho$ adaptation improves convergence speed. Moreover, even with adaptive parameter updates, ADMM can still exhibit slow convergence, especially when problems are solved to tight optimality tolerances.

In this paper, we show that the convergence speed of ADMM is limited when we treat
every constraint alike, and introduce a class of \textit{active set} aware
$\rho$ update rules to overcome this. These rules adapt the diagonal components of $\rho$ on a
per-constraint basis in a way that is consistent with the emerging pattern of
active and inactive constraints. We prove that a subset of active set aware rules
achieves a contraction factor that can be made \textit{arbitrarily}
small. This is in contrast to the scalar case, where on some problems optimal $\rho$ selection can at best achieve a convergence factor of  $1/2$~\cite{optimal_rho}. We
provide a global convergence analysis of $\rho$-adaptive ADMM, which also 
applies to standard methods from the literature. The rules are cheap to evaluate and integrate directly into a standard quadratic programming (QP) solver, where on optimal control
benchmarks we observe the sharp convergence the theory predicts, and on the
Maros--M\'{e}sz\'{a}ros set~\cite{maros_meszaros} the solver is competitive, in terms of reliability and performance, with state-of-the-art QP solvers. Our theory assumes a strongly
convex objective and a polyhedral feasible set $\{w : a \le Gw \le b\}$ with
$G$ full row-rank, but in the experiments we drop both assumptions and still
observe accelerated convergence.

The rest of the paper is organized as follows. In \Cref{sec:background}, we review the necessary technical background on ADMM for QPs. In \Cref{sec:per_constraint_adaptation}, we introduce a set of properties defining the class of per-constraint $\rho$ adaptation rules that we analyze, and we present two concrete examples that will be evaluated numerically. \Cref{sec:theoretical_analysis} develops a global convergence analysis of $\rho$-adaptive ADMM,
and shows how per-constraint
adaptation breaks the worst-case $1/2$ convergence ceiling associated with
scalar schemes. \Cref{sec:numerical_experiments} tests the proposed rules on
optimal control benchmarks and the Maros--M\'{e}sz\'{a}ros set. \Cref{sec:conclusion}
concludes and discusses future directions.

\section{Background}
\label{sec:background}
Consider the quadratic program
\begin{equation}
\label{eq:qp_general}
\begin{aligned}
\minimize_w &\quad \tfrac{1}{2} w^{\top} H w + g^{\top} w \\
\text{subject to:} &\quad a \leq G w \leq b
\end{aligned}
\end{equation}
where $H = H^{\top} \succ 0$, $H \in \mathbb{R}^{n_w\times n_w}$, $G \in \mathbb{R}^{n_c \times n_w}$, and $a \leq b$ component-wise. We assume that the problem is feasible. Introducing the diagonal matrix of penalty parameters $\rho \in \mathbb{R}^{n_c\times n_c}$, $\rho \succ 0$, and the corresponding augmented Lagrangian
\[
\begin{aligned}
\mathcal{L}_{\rho} (w, z, y) &= \frac{1}{2} w^{\top} H w + g^{\top} w + \mathcal{I}_{[a, b]}(z)
+ y^{\top}(Gw - z) + \frac{1}{2} \|Gw - z\|^2_{\rho} \,,
\end{aligned}
\]
where $\mathcal{I}_{[a,b]}$ is the indicator function of the box $[a,b]$, ADMM alternates between minimizing $\mathcal{L}_{\rho}$ over $w$ and $z$, followed by a dual update. For Problem~\eqref{eq:qp_general}, the iterations take the form
\begin{equation}
\label{eq:admm_iters_general}
\begin{aligned}
    w^{(k+1)} &= -(H + G^{\top} \rho G)^{-1}(g + G^{\top}(y^{(k)} - \rho z^{(k)})) \\
    z^{(k+1)} &= \Pi_{[a,b]}\left(G w^{(k+1)} + \rho^{-1} y^{(k)}\right) \\
    y^{(k+1)} & = y^{(k)} + \rho (Gw^{(k+1)} - z^{(k+1)})
\end{aligned}
\end{equation}
where superscripts denote iteration count. The termination criteria of ADMM are typically expressed in terms of the primal residual $r_p^{(k+1)} = Gw^{(k+1)} - z^{(k+1)}$ and dual residual $r_d^{(k+1)} = G^{\top}\rho(z^{(k)} - z^{(k+1)})$, stated here for fixed~$\rho$ to ease notation. We refer to~\cite{admm_boyd} for a comprehensive treatment of ADMM.


The convergence behavior of ADMM for QPs is well understood. When the primal-dual solution of~\eqref{eq:qp_general} satisfies the Linear Independence Constraint Qualification (LICQ) condition and strict complementarity, the algorithm goes through several dynamical regimes, eventually achieving linear convergence when the iterates approach the solution~\cite{boley,GP2017}. When $G$ is full row-rank (requiring $n_c \le n_w$) the iterates converge globally at a linear rate with a  convergence factor that can be characterized in terms of the algorithm parameters. 
The optimal scalar penalty ($\rho = \varrho I$) is derived in~\cite{optimal_rho}, and the more general problem of choosing a
diagonal~$\rho$ to optimize the convergence rate is studied in~\cite{giselsson_dr}.
However, these optimal choices depend on the spectrum of $(G H^{-1} G^\top)^{-1}$, which is expensive to compute for large problems and undefined when $G$ is rank-deficient.
For these reasons, several heuristics have been proposed that aim at accelerating convergence by changing the common penalty factor $\varrho$ during the execution of the algorithm~\cite{admm_boyd, osqp, sra, wholberg_rb}. We refer to these approaches as \textit{scalar} adaptive schemes, because they modify $\rho$ by a common factor. One of the simplest rules is
\begin{equation}
\label{eq:vanilla_rb}
\varrho^{(k+1)} = \begin{cases}
    \mu \varrho^{(k)} &\quad \text{if } \|r_p^{(k+1)}\| \geq \beta \|r_d^{(k+1)}\| \\
    \mu^{-1} \varrho^{(k)} & \quad \text{if } \|r_d^{(k+1)}\| \geq \beta \|r_p^{(k+1)}\| \\
    \varrho^{(k)} &\quad \text{otherwise}
\end{cases}
\end{equation}
where $\beta, \mu > 1$. \Cref{eq:vanilla_rb} is an instance of a \textit{residual-balancing} heuristic.

The standard convergence analysis of ADMM assumes a fixed penalty
parameter.
When $\varrho$ changes across iterations, conditions for convergence
have been established~\cite{adaptive_admm_convergence}, but these results do not explain
the empirical observation that adapting~$\rho$ generally improves
convergence speed.
The literature on $\rho$-adaptive schemes also includes approaches that exploit the block structure of the matrix $G$ by adapting a separate scalar
penalty per constraint block~\cite{phd_thesis,wholberg_multiblock}. Empirically, such \textit{multi-block} approaches improve the convergence speed consistently~\cite{wholberg_multiblock}, but they do not apply when $G$ is dense. This line of work suggests that exploiting per-constraint information
when updating~$\rho$ can be beneficial, but also in this case, to the best
of our knowledge, no systematic theoretical analysis is available.

There also exist acceleration strategies for ADMM that do not involve $\rho$ adaptation. Notably, several schemes closely related to Nesterov acceleration~\cite{nesterov} have been proposed in the literature. However, the class of QP problems often falls outside of the assumptions that guarantee accelerated convergence~\cite{goldstein_fast_admm}. Nesterov acceleration instead provably improves the convergence rate of Douglas-Rachford (DR) splitting on QPs with positive-definite Hessian~\cite{patrinos_drs}, however this result is particularly useful only when the feasible set admits a cheap projection, like in the box-constrained case.

\section{Per-constraint penalty adaptation}
\label{sec:per_constraint_adaptation}
We now set the stage for our analysis of ADMM with per-constraint penalty adaptation. We consider a scenario where an adaptive scheme can change the diagonal components of $\rho$ during the execution of the algorithm. In particular, every $K \geq 1$ iterations we apply an update-rule, denoted by $\Psi$, such that, after performing the $y$-update in~\eqref{eq:admm_iters_general}, we compute
\begin{equation}
\label{eq:psi_def}
\rho^{(k+1)} = \Psi(\rho^{(k)}) \,.
\end{equation}
The algorithm logic is summarized in \Cref{algo:algorithm}, where,
in order to keep the notation simple, we refer to iterates~\eqref{eq:admm_iters_general}, even though $\rho$ is changing across iterations. Note that because we specified that $\rho$ changes every $K$ iterations, after we perform the last dual update, one can interpret \Cref{algo:algorithm} as repeatedly running blocks of $K$ fixed-$\rho$ ADMM iterations, each followed by a $\rho$ update.
When $\rho$ changes across iterations, the dual residual can be computed as $r_d^{(k+1)} = G^{\top} \rho^{(k)}(z^{(k)} - z^{(k+1)})$.
\begin{remark}
We write $\Psi(\rho^{(k)})$ for notational simplicity, but do not require $\Psi$ to be just a function of $\rho^{(k)}$. In general $\Psi$ can access the whole ADMM history. 
\end{remark}
\begin{remark}
    Because $\rho$ is always a diagonal matrix, in the following we denote by $\rho_i$ its $i$-th diagonal component. Similarly $\Psi(\rho)_i$ denotes the $i$-th diagonal component of the diagonal matrix returned by $\Psi$.
\end{remark}
\begin{algorithm}
\caption{ADMM with adaptive $\rho$}
\label{algo:algorithm}
\begin{algorithmic}[1]
    \STATE Initialize $w^{(0)}$, $z^{(0)}$, $y^{(0)}$, and $\rho^{(0)}$
    \FOR{$k = 0,1,2,\ldots$}
        \STATE Update
        $w^{(k+1)},z^{(k+1)},y^{(k+1)}$
        according to~\eqref{eq:admm_iters_general}
        \IF{
            $\lVert r_{\mathrm{p}}^{(k+1)} \rVert \leq \varepsilon$
            \textbf{and}
            $\lVert r_{\mathrm{d}}^{(k+1)} \rVert \leq \varepsilon$
        }
            \RETURN
        \ENDIF
        \IF{$(k+1) \bmod K = 0$}
            \STATE
            $\rho^{(k+1)} \gets \Psi\bigl(\rho^{(k)}\bigr)$
        \ENDIF
    \ENDFOR
\end{algorithmic}
\end{algorithm}
In the following, we will often refer to \Cref{algo:algorithm} simply as ADMM. Whenever it isn't clear from the context, we will specify whether we are talking about the fixed or adaptive-$\rho$ version.

\subsection{Properties of per-constraint adaptive rules}
We introduce a few properties that describe the class of $\rho$ update rules we are interested in analyzing. 
The first property we consider is \textit{boundedness}, and it simply requires $\Psi$ to generate updates that are bounded away from $0$ and $+\infty$.
\begin{definition}[Boundedness]
We say that $\Psi$ is \textit{bounded} if there exist $0 < \underline{\rho} < \overline{\rho}$ such that $\underline{\rho} I \preceq \rho \preceq \overline{\rho} I$ implies
\[
\underline{\rho} I \preceq \Psi(\rho) \preceq \overline{\rho} I \,.
\]
\end{definition}
From the definition of boundedness, it immediately follows that if we initialize \Cref{algo:algorithm} such that $\underline{\rho} I \preceq \rho^{(0)} \preceq \overline{\rho} I$, and $\Psi$ is bounded, then the sequence $\rho^{(k)}$ remains bounded: $\underline{\rho} I \preceq \rho^{(k)} \preceq \overline{\rho} I$ for all $k$.

The next property requires $\rho$ updates to be independent of the basis chosen for the optimization variables $w$. This means that we require $\Psi$ to aggregate only constraints-related information.
\begin{definition}[Properness]
We say that $\Psi$ is \textit{proper} if it can be evaluated from quantities that are independent of the basis chosen for the optimization variables $w$. 
\end{definition}
Note that requiring $\Psi$ to be proper rules out many residual-balancing heuristics like~\eqref{eq:vanilla_rb}.
Properness won't actually come into play for most of the analysis, but it will be crucial in order to generalize our results to non box-constrained problems.

Finally, we introduce the key property that yields qualitatively different convergence behavior for \Cref{algo:algorithm}, compared to the most prominent $\rho$-adaptive schemes found in the literature. Informally, an \textit{active set aware} $\Psi$ will increase penalty parameters associated to constraints that are violated at the current iterates, while decreasing the remaining ones. To describe this property formally we introduce the following definition.

\begin{definition} \label{def:a-constrained}
Let $\mathbb{A} = \mathbb{A}^+ \cup \mathbb{A}^- \subseteq \{1,2,\dots,n_c\}$. At iteration $k$, ADMM iterates are $\mathbb{A}$-constrained if the following holds, for $l\in\{k-1, k\}$
\[
\begin{aligned}
    z_i^{(l+1)} &= b_i \quad \text{if } i \in \mathbb{A}^+ \\
    z_i^{(l+1)} &= a_i \quad \text{if } i \in \mathbb{A}^- \\
    z_i^{(l+1)} &\in (a_i, b_i) \quad \text{otherwise}.
\end{aligned}
\]
\end{definition}
More informally, ADMM iterates are $\mathbb{A}$-constrained whenever the associated active set is described by $\mathbb{A}$ for multiple consecutive iterations. Note that this property identifies regimes of ADMM dynamics where the projector $\Pi_{[a,b]}$ acts according to a fixed affine operator.
\\
We are now ready to introduce active set awareness.
\begin{definition}[Active set awareness]
We say that $\Psi$ is \textit{active set aware} if, whenever ADMM iterates are $\mathbb{A}$-constrained at iteration $k$, we have
\[
\begin{aligned}
\Psi(\rho^{(k)})_i  \geq \rho_i^{(k)} &\quad \text{if } i \in \mathbb{A} \\
\Psi(\rho^{(k)})_i \leq \rho_i^{(k)} &\quad \text{otherwise.}
\end{aligned}
\]
\end{definition}
Notice that the trivial update rule $\Psi(\rho) = \rho$ is active set aware. Indeed, one may consider the definition given above as a \textit{weak} version of this property, and in fact we will soon introduce a stronger variant. Nevertheless, even the basic form of active set awareness is enough to generate interesting behavior. Before proceeding, we highlight a basic property of bounded and active set aware $\rho$ update rules.

\begin{proposition}
\label{prop:rho_convergence}
Suppose that $\underline{\rho} I \preceq \rho^{(0)} \preceq \overline{\rho} I$, and $\Psi$ is bounded and active set aware. Assume further that after iteration $\bar{K}$ ADMM is forever $\mathbb{A}$-constrained, for some $\mathbb{A}$. Then
\[
\rho^{(k)} \to \rho^{\infty} \,,\quad \text{as } k \to \infty\,
\]
for some $\rho^{\infty}$ such that
\[
\underline{\rho} I \preceq \rho^{\infty} \preceq \overline{\rho} I \,.
\]
\end{proposition}
\begin{proof}
The definitions of boundedness and active set awareness immediately imply that if the active set remains fixed, when $i \in \mathbb{A}$ we have that $\rho_i^{(k)}$ is a non-decreasing, $\overline{\rho}$ upper-bounded sequence, and otherwise $\rho_i^{(k)}$ is non-increasing and $\underline{\rho}$ lower-bounded. These observations imply convergence of $\rho^{(k)}$ to some $\rho^{\infty}$ satisfying $\underline{\rho} I \preceq \rho^{\infty} \preceq \overline{\rho} I$.
\end{proof}
The previous proposition suggests a stronger notion of active set awareness.
\begin{definition}[Strong active set awareness]
A bounded $\Psi$ is \textit{strongly active set aware} if, whenever ADMM is $\mathbb{A}$-constrained from $\bar{K}$ onward, we have
\[
\rho^{(k)} = \rho^{\infty}, \quad \forall \, k \geq \bar{K}'
\] 
for some $\bar{K}' \geq \bar{K}$, and moreover
\[
\begin{aligned}
    \rho_i^{\infty} = \overline{\rho} \quad \text{if } i \in \mathbb{A}, \quad
    \rho_i^{\infty} = \underline{\rho} \quad \text{otherwise.}
\end{aligned}
\]
\end{definition}

\subsection{Examples of per-constraint rules}
\label{sec:per_constraint_adaptation_examples}
A first example of bounded, proper and active set aware update rule is given by $\Psi_1$, defined as follows
\begin{equation}
\label{eq:psi1}
\begin{aligned}
    \hat{\rho}_i &= \rho_i^{(k)} \sqrt{\frac{ \max\{|Gw^{(k+1)} - z^{(k+1)}|_i\,, \eta\} }{ \max\{\rho^{(k)}_i|z^{(k)} - z^{(k+1)}|_i\,, \eta\}  }} \\
    \tilde{\rho}_i &= \Pi_{[\underline{\rho}, \overline{\rho}]}\big(\hat{\rho}_i\big) \\
    \Psi_1\big(\rho^{(k)}\big)_i &= \big(\rho_i^{(k)}\big)^{\alpha} \big(\tilde{\rho}_i\big)^{1 - \alpha} \,,
\end{aligned}
\end{equation}
where $\eta > 0$ and $\alpha \in (0, 1)$. From the definition of $\tilde{\rho}$ we see that $\Psi_1$ is bounded, and since it is defined in terms of $\rho$ and other quantities in the basis of constraints, it is also proper.  In the following proposition we prove that $\Psi_1$ is active set aware.
\begin{proposition}
\label{prop:psi1_asa}
    $\Psi_1$ is active set aware.
\end{proposition}
\begin{proof}
Let ADMM be $\mathbb{A}$-constrained at iteration $k$. We need to prove
the two inequalities in the definition of active set awareness. By assumption, $z_i^{(k+1)} = z_i^{(k)} = a_i$ for $i \in \mathbb{A}^-$, while $z_i^{(k+1)} = z_i^{(k)} = b_i$ for $i \in \mathbb{A}^+$. Therefore, for all $i \in \mathbb{A}$, $\hat{\rho}_i \geq \rho_i^{(k)}$. Furthermore, since $\Psi_1$ is bounded, $\rho_i^{(k)} \leq \overline{\rho}$, and therefore we also have $\tilde{\rho}_i \geq \rho_i^{(k)}$. The last step in~\eqref{eq:psi1} then gives $\rho_i^{(k+1)} \geq \rho_i^{(k)}$.
Now take $i \notin \mathbb{A}$. Then, because ADMM iterates are $\mathbb{A}$-constrained at $k$, we have, for $l \in \{k, k-1\}$
\[
\begin{aligned}
z_i^{(l+1)} &\in (a_i, b_i) \implies \\
 z_i^{(l+1)} &= (Gw^{(l+1)})_i + \big(\rho^{(l)}_i\big)^{-1} y_i^{(l)} \implies \\
 y_i^{(l+1)} &= 0 \,.
\end{aligned}
\]
Since in particular $y_i^{(k)} = 0$, we have $z_i^{(k+1)} = (Gw^{(k+1)})_i + \big(\rho^{(k)}_i\big)^{-1} y_i^{(k)} = (Gw^{(k+1)})_i$. Thus $\hat{\rho}_i \leq \rho_i^{(k)}$. Following the same reasoning as in the $i \in \mathbb{A}$ case gives $\rho_i^{(k+1)} \leq \rho_i^{(k)}$ and concludes the proof.
\end{proof}

When the problem is box-constrained, because $r_d^{(k+1)} = \rho^{(k)}(z^{(k)} - z^{(k+1)})$, $\Psi_1$ can be seen as a per-constraint residual balancing heuristic, closely related to the ones proposed in~\cite{osqp, wholberg_rb}. 

The most important parameter in $\Psi_1$ is the tolerance $\eta$. When ADMM iterates are $\mathbb{A}$-constrained, $\eta$ (together with $\alpha$) controls how aggressive the updates are. At the same time however $\eta$ also determines the residual scale at which $\Psi_1$ begins to lose resolution, due to clipping of the numerator and denominator in $\hat{\rho}$. For this reason, the value of $\eta$ should be roughly of the order of magnitude of the residual tolerance for the termination condition. Default parameters for $\Psi_1$ are discussed more in detail in \Cref{sec:numerical_experiments}.

We now introduce $\Psi_2$, which is instead an example of a strongly active set aware update rule. The value of this rule is given by its great simplicity.
\begin{equation}
\label{eq:psi2}
\begin{aligned}
\hat{\rho}_i &= \begin{cases}
    \mu \rho_i^{(k)} \quad &\text{if } z_i^{(k+1)} \in \{a_i, b_i\} \\
    \mu^{-1} \rho_i^{(k)} \quad &\text{if } z_i^{(k+1)} \in (a_i, b_i)
\end{cases}    \\
\Psi_2(\rho^{(k)})_i &= \Pi_{[\underline{\rho},\overline{\rho}]}\big(\hat{\rho}_i\big)
\end{aligned}
\end{equation}
where $\mu > 1$. It follows immediately from its definition that $\Psi_2$ is bounded and proper.

\begin{proposition}
\label{prop:psi2_sasa}
$\Psi_2$ is strongly active set aware.
\end{proposition}
\begin{proof}
Let ADMM be $\mathbb{A}$-constrained for all $k \geq \bar{K}$. This implies that whenever $i \in \mathbb{A}$
$z_i^{(k)} \in \{a_i, b_i\}$ for all $k \geq \bar{K}$. Consider the sequence of $\rho$ updates after $\bar{K}$, at iterations $\{k_n\}_{n=1}^{\infty}$, with $k_1 \geq \bar{K}$. By the definition of $\Psi_2$, $\rho_i^{(k_n+1)} = \min\{\mu^n \rho_i^{(k_1)}, \overline{\rho}\}$. Because $\mu > 1$, there exists $n \geq 1$ such that $\rho_i^{(k)} = \overline{\rho}$ for all $k \geq k_n$.
A similar argument applies to the case $i \notin \mathbb{A}$.
\end{proof}

We introduce $\Psi_2$ both to provide an example of strongly active set aware update rules, and to showcase how per-constraint adaptation is effective even when employing very simple heuristics. More details on the numerical evaluation of $\Psi_2$ and its comparison with $\Psi_1$ are found in \Cref{sec:numerical_experiments}.

\section{Theoretical analysis}
\label{sec:theoretical_analysis}
Our theoretical analysis of \Cref{algo:algorithm} is divided in two main parts. The first argues for global convergence and is independent of whether we consider $\rho$-update rules that operate per-constraint or not. Instead in the second part we show how active set aware update rules accelerate convergence over single penalty parameter schemes.

In order to keep the analysis more straightforward and the notation lighter, we start by focusing on \textit{box-constrained} problems, where $G = I$. However, in \Cref{sec:beyond_box_constrained} we show that the results developed here apply to the more general setting where $G$ is full row-rank. It is beyond the scope of this paper to analyze the case where $G$ is row-rank deficient, however in the numerical evaluation performed in \Cref{sec:numerical_experiments} we impose no constraints on $G$ (which is row-rank deficient in almost all problems considered) and still observe accelerated convergence.
\\
Note that when $G = I$ in Problem~\eqref{eq:qp_general}, ADMM iterates read 
\begin{equation}
\label{eq:admm_iters}
\begin{aligned}
    w^{(k+1)} &= - (H + \rho^{(k)})^{-1} \left(g + y^{(k)} - \rho^{(k)} z^{(k)}\right) \\
    z^{(k+1)} &= \Pi_{[a, b]}\left(w^{(k+1)} + (\rho^{(k)})^{-1} y^{(k)}\right) \\
    y^{(k+1)} &= y^{(k)} + \rho^{(k)} \left(w^{(k+1)} - z^{(k+1)} \right) \,.
\end{aligned}
\end{equation}

\subsection{Global convergence}
In this section we give conditions for global convergence of \Cref{algo:algorithm}, when the $\rho$-update rule $\Psi$ is bounded. For notational convenience we temporarily drop iteration superscripts, as we will mostly focus on relationships between the ADMM state in consecutive iterations. Variables without any superscript (like $z$, $\rho$) should be interpreted as being associated to a generic iteration, while the $^+$ superscript denotes their value after an update (for example $z^+$, $\rho^+$). In the following we will refer to \textit{scaled} dual variables, which are defined as
\[
u^{(k)} = (\rho^{(k)})^{-1}y^{(k)}\,,\quad u^{\star} = (\rho^{(k)})^{-1} y^{\star} \,,
\]
and we introduce the $\rho$-weighted norm
\[
\|(z, u)\|_{\rho} = \sqrt{\|z\|_{\rho}^2 + \|u\|_{\rho}^2}\,.
\]
Through the $\|(\cdot,\cdot)\|_{\rho}$ norm we define the time-varying metric
\begin{align*}
V^{(k)} &= \sqrt{\|z^{(k)} - z^{\star}\|^2_{\rho^{(k)}} + \|y^{(k)} - y^{\star}\|^2_{(\rho^{(k)})^{-1}}} \\
&= \|(z^{(k)}, u^{(k)}) - (z^{\star}, u^{\star})\|_{\rho^{(k)}} \,.
\end{align*}
\begin{remark}
Before giving an outline of the argument we make the simple observation that \textit{bounded} $\rho$-update rules must satisfy the following relationship
\begin{equation}
    |\log\rho_i^+ - \log \rho_i| \leq \beta
\end{equation}
for some value of $\beta > 0$. The above is always true with $\beta = \log \overline{\rho} - \log \underline{\rho}$. For a specific rule $\Psi$, however, it may be possible to give less conservative estimates. Indeed for $\Psi_1$ one can take $\beta = (1 - \alpha) (\log \overline{\rho} - \log\underline{\rho})$, while for $\Psi_2$ we have $\beta = \log\mu$.
\end{remark}
The argument is developed through the following key steps
\begin{enumerate}
    \item We will first prove that there exists $q^{\star} \in (0,1)$ s.t. for every $\rho$ bounded by $\underline{\rho} I \preceq \rho \preceq \overline{\rho} I$, the dynamics of iterates~\eqref{eq:admm_iters} with fixed $\rho$ is a $q^{\star}$-contraction, with respect to an appropriate norm.
    \item We then show that when $\Psi$ is bounded, regressions in the standard ADMM Lyapunov function that may be caused by $\rho$-updates can be controlled.
    \item The previous two steps imply that, as long as the rate of $\rho$ updates is slow enough, the natural contractive tendency of ADMM is preserved, thus ensuring convergence.
\end{enumerate}

\begin{theorem}
\label{thm:admm_contraction}
Let $F_{\rho}(z, u) : (\mathbb{R}^{n_w}, \mathbb{R}^{n_w}) \to (\mathbb{R}^{n_w}, \mathbb{R}^{n_w})$ be the one-step forward operator of iterates~\eqref{eq:admm_iters}, and assume that $\underline{\rho} I \preceq \rho \preceq \overline{\rho} I$, with $0 < \underline{\rho} < \overline{\rho}$. Let $M = \max \{\lambda \in \sigma(H) \}$ and $m = \min\{\lambda \in \sigma(H)\}$, and define
\[
q^{\star} = \max_{\lambda \in [\frac{m}{\overline{\rho}}, \frac{M}{\underline{\rho}}]} \frac{\sqrt{1 + \lambda^2}}{1 + \lambda} < 1 \,.
\]
For all $z, \tilde{z}$ and $u, \tilde{u}$, we have
\[
\|F_{\rho}\left(z, u\right) - F_{\rho}\left(\tilde{z}, \tilde{u}\right)\|_{\rho} \leq q^{\star} \|(z, u) - (\tilde{z}, \tilde{u})\|_{\rho} \,.
\]
\end{theorem}
\begin{proof}
Let $\Delta z=z-\tilde z$ and $\Delta u=u-\tilde u$. From the $w$-update,
\[
\begin{aligned}
\Delta w &= -(H+\rho)^{-1}\rho(\Delta u-\Delta z),\\
\Delta s &:= w+u-(\tilde w+\tilde u)\\
&= (H+\rho)^{-1}\rho\,\Delta z
  + (I-(H+\rho)^{-1}\rho)\Delta u.
\end{aligned}
\]
Equivalently, let $\Delta\bar{s}=\rho^{1/2}\Delta s$, $\Delta\bar{z}=\rho^{1/2}\Delta z$, and $\Delta\bar{u}=\rho^{1/2}\Delta u$. With $S_\rho=\rho^{-1/2}H\rho^{-1/2}$,
\[
\Delta\bar{s}=(I+S_\rho)^{-1}\Delta\bar{z}
 +(I+S_\rho)^{-1}S_\rho\Delta\bar{u}.
\]
The remaining argument follows the usual fixed-$\rho$ ADMM contraction proof, with the constants made uniform in $\rho$. Since $F_\rho(z,u)=\left(\Pi_{[a,b]}(w+u),\,w+u-\Pi_{[a,b]}(w+u)\right)$ and $\Pi_{[a,b]}$ is firmly non-expansive in the diagonal $\rho$-weighted inner product,
\[
\|F_\rho(z,u)-F_\rho(\tilde z,\tilde u)\|_\rho
\leq \|\Delta s\|_\rho
=\|\Delta\bar{s}\|.
\]
Diagonalizing $S_\rho=U\Lambda U^{\top}$ shows that the linear map $(\Delta\bar z,\Delta\bar u)\mapsto \Delta\bar s$ decouples coordinatewise. For an eigenvalue $\lambda_i\in\sigma(S_\rho)$, the corresponding squared singular value is $(1+\lambda_i)^{-2}(1 + \lambda_i^2)$, and therefore
\[
\|\Delta \bar{s}\| \leq q_{\rho} \|(\Delta \bar{z}, \Delta \bar{u})\| = q_{\rho} \|(\Delta z, \Delta u)\|_{\rho}
\]
where $q_{\rho} := \max_{\lambda \in \sigma (S_{\rho})} \sqrt{1 + \lambda^2}/(1 + \lambda) < 1$. It remains only to make this bound uniform over admissible $\rho$. From $\underline{\rho}I\preceq \rho \preceq \overline{\rho}I$, we have $\lambda_{\max}(S_{\rho}) \leq M/\underline{\rho}$ and $\lambda_{\min}(S_{\rho}) \geq m/\overline{\rho}$.
Therefore
\[
q_{\rho} \leq q^{\star} = \max_{\lambda \in [\frac{m}{\overline{\rho}}, \frac{M}{\underline{\rho}}]} \frac{\sqrt{1 + \lambda^2}}{1 + \lambda} < 1
\]
which gives the desired contraction.
\end{proof}
We now record how the scaled dual variables change when $\rho$ is updated. The important point is that bounded changes in $\log\rho_i$ lead to bounded expansion of the weighted metric. We introduce
\begin{equation}
\label{eq:u_hat}
\hat{u}^+ = \rho^{-1} y^+\,\quad \hat{u}^{\star} = \rho^{-1} y^{\star} \,,
\end{equation}
namely the scaled dual variables after the $w,z,y$ update, but before the $\rho$ update happening in the same iteration.
\begin{theorem}
\label{thm:metric_drift}
    Let $\hat{u}^+$ and $\hat{u}^{\star}$ be defined as in~\eqref{eq:u_hat}, and assume that $|\log \rho_i^+ - \log \rho_i| \leq \beta$ for all $i = 1,\dots, n_c$ and some $\beta > 0$. Then it follows
    \[
    \|(z^+, u^+) - (z^{\star}, u^{\star})\|_{\rho^+} \leq e^{\frac{\beta}{2}} \|(z^+, \hat{u}^+) - (z^{\star}, \hat{u}^{\star})\|_{\rho}\,.
    \]
\end{theorem}

\begin{proof}
Componentwise, the assumption gives $e^{-\beta}\rho_i \leq \rho_i^+ \leq e^\beta\rho_i$. It also gives $(\rho_i^2/\rho_i^+)\leq e^\beta \rho_i$. Moreover $u^+=(\rho^+)^{-1}\rho\hat u^+$ and $u^\star=(\rho^+)^{-1}\rho\hat u^\star$. Hence
\[
\begin{aligned}
\|z^+-z^\star\|_{\rho^+}^2
\leq e^\beta\|z^+-z^\star\|_\rho^2, \quad
\|u^+-u^\star\|_{\rho^+}^2
\leq e^\beta\|\hat u^+-\hat u^\star\|_\rho^2.
\end{aligned}
\]
Adding the two estimates and taking square roots proves the claim.
\end{proof}
\Cref{thm:admm_contraction,thm:metric_drift} together yield a condition for global convergence of the proposed ADMM variant.
\begin{theorem}
\label{thm:global_convergence}
When $G = I$ in Problem~\eqref{eq:qp_general}, if $\underline{\rho} I \preceq \rho^{(0)} \preceq \overline{\rho} I$ and $\Psi$ is bounded, \Cref{algo:algorithm} converges to the solution $(w^{\star}, z^{\star}, y^{\star})$ if the frequency of $\rho$ updates satisfies
\[
K > - \frac{\beta}{2 \log q^{\star}} \,.
\]
\end{theorem}
\begin{proof}
Track the time-varying metric $V^{(k)}$.
Over each block of $K$ fixed-$\rho$ ADMM iterations, \Cref{thm:admm_contraction} gives
\[
\begin{aligned}
\|(z^{(lK+K)}, \hat u^{(lK+K)})-(z^\star,\hat u^\star)\|_{\rho^{(lK)}}
\leq (q^\star)^K V^{(lK)} .
\end{aligned}
\]
Applying \Cref{thm:metric_drift} to the subsequent $\rho$ update gives the block recursion
\[
V^{((l+1)K)} \leq e^{\frac{\beta}{2}}(q^\star)^K V^{(lK)}.
\]
Thus $V^{(lK)}$ contracts whenever
\[
\begin{aligned}
    e^{\frac{\beta}{2}} (q^{\star})^K < 1 \iff
    K > - \frac{\beta}{2 \log q^{\star}} \,.
\end{aligned}
\] 
Defining $\xi=e^{\frac{\beta}{2}}(q^\star)^K\in(0,1)$ gives $V^{(lK)} \leq \xi^l V^{(0)} \to 0$.
The intermediate iterates in each block also converge because they are obtained by a uniformly contractive fixed-$\rho$ map. Since $\rho^{(k)}$ is bounded above and away from zero, convergence of $V^{(k)}$ implies $z^{(k)}\to z^\star$ and $y^{(k)}\to y^\star$, and the $w$-update then gives $w^{(k)}\to w^\star$.
\end{proof}

\Cref{thm:global_convergence} provides convergence guarantees that are more useful conceptually rather than in practice. This result identifies a key mechanism (expansion vs. contraction of the time-varying metric $V^{(k)}$) that can be exploited to guarantee convergence, and it points out the key dials that one should turn to achieve such objective. In particular it gives solid ground to the basic intuition that lower update frequencies (i.e. increasing $K$) lead to a more stable algorithm. However, the condition
\begin{equation}
\label{eq:K_condition}
K > -\frac{\beta}{2 \log q^{\star}}
\end{equation}
is often quite conservative, especially for per-constraint, active set aware update rules, which, as highlighted by the numerical evaluation in \Cref{sec:numerical_experiments}, seem to tolerate higher update frequencies much better than scalar rules. For this reason, in practice we do not try to choose $K$ as prescribed by~\eqref{eq:K_condition}.

It is worth pointing out that this analysis of global convergence only depends on the property of boundedness, and therefore it isn't in any way specific to per-constraint adaptive rules, but rather it can be readily applied to scalar adaptive mechanisms, like the basic residual balancing heuristic~\eqref{eq:vanilla_rb}, and other approaches in the literature~\cite{sra, osqp}.

\subsection{Active-set identification and subsequent dynamics}
The global convergence result proved in the last section is the first step in our analysis, however it does not highlight how $\rho$ updates (particularly with a per-constraint rule) may accelerate convergence. This is what we set out to show in the following sections.
What follows is an intermediate step towards this objective, where we show that convergence implies \textit{finite-time active set identification}, meaning that from a certain point onward, ADMM iterates are always $\mathbb{A}$-constrained, where $\mathbb{A}$ is the set of active constraints at the solution. This behavior is a well known phenomenon of ADMM dynamics for fixed $\rho$~\cite{GP2017}, but here we generalize the result to the adaptive setting.

\begin{remark}
The results in this section only require that \Cref{algo:algorithm} converges, but do not rely on the specific argument or mechanism that ensures convergence. For this reason, in our assumptions below we are agnostic about such mechanism, and do not explicitly rely on \Cref{thm:global_convergence}.
\end{remark}

\begin{theorem}
\label{thm:active_set_id}
Suppose that the iterates generated by \Cref{algo:algorithm} converge to the solution, and that $\Psi$ is bounded, with $\underline{\rho} I \preceq \rho^{(0)} \preceq \overline{\rho} I$. Furthermore, assume that $w^{\star}, y^{\star}$ satisfy strict complementarity, that is, $y_i^{\star} = 0 \iff w_i^{\star} \in (a_i, b_i)$.
Denote by $\mathbb{A}$ the set of active constraints at the solution. There exists $\bar{K} > 0$ such that $\forall k > \bar{K}$ the iterates generated by \Cref{algo:algorithm} are $\mathbb{A}$-constrained.
\end{theorem}
\begin{proof}
Strict complementarity implies that there exists $\delta_1 > 0$ such that for all $\underline{\rho} I \preceq \rho \preceq \overline{\rho} I$, we have
\[
\begin{aligned}
    w_i^{\star} + \frac{y_i^{\star}}{\rho_i} = w_i^{\star} \in [a_i + \delta_1, b_i-\delta_1] &\quad \text{if } w_i^{\star} \in (a_i, b_i) \\
    w_i^{\star} + \frac{y_i^{\star}}{\rho_i} > b_i + \delta_1 &\quad \text{if } w_i^{\star} = b_i \\
    w_i^{\star} + \frac{y_i^{\star}}{\rho_i} < a_i - \delta_1 &\quad \text{if } w_i^{\star} = a_i \,. \\
\end{aligned}
\]
Our assumptions imply that ADMM converges to $w^{\star}, z^{\star}, y^{\star}$. Therefore
\[
\begin{aligned}
\|w^{(k+1)} + (\rho^{(k)})^{-1} y^{(k)} - w^{\star} - (\rho^{(k)})^{-1} y^{\star}\|_{\infty} &\leq \\
\|w^{(k+1)} - w^{\star}\|_{\infty} + \frac{1}{\underline{\rho}} \|y^{(k)} - y^{\star}\|_{\infty} 
&\to 0 \,.
\end{aligned}
\]
and thus choosing $\delta_2$ such that $0 < \delta_2 < \delta_1$, there exists $\bar{K} > 0$ such that
for all $k \geq \bar{K}$
\begin{equation}
\label{eq:as_id_inf_norm_bound}
\|w^{(k+1)} + (\rho^{(k)})^{-1} y^{(k)} - w^{\star} - (\rho^{(k)})^{-1} y^{\star}\|_{\infty} \leq \delta_2 \,.
\end{equation}
Now take $i$ such that $w_i^{\star} \in (a_i, b_i)$. Then Inequality~\eqref{eq:as_id_inf_norm_bound} implies that $w_i^{\star} - \delta_2 < w_i^{(k+1)} + y_i^{(k)}/\rho_i^{(k)} < w_i^{\star} + \delta_2$ for $k \geq \bar{K}$. Hence $w_i^{(k+1)} + (\rho_i^{(k)})^{-1} y_i^{(k)} \in (a_i, b_i)$, because $\delta_2 < \delta_1$. Thus, for all $k \geq \bar{K}$,
\[
\begin{aligned}
z_i^{(k+1)} = \Pi_{[a_i, b_i]} \left(w_i^{(k+1)} + \frac{y_i^{(k)}}{\rho_i^{(k)}}\right) = w_i^{(k+1)} + \frac{y_i^{(k)}}{\rho_i^{(k)}}\, \in (a_i, b_i).
\end{aligned}
\]
Now take instead $i$ such that $w_i^{\star} = b_i$. Then, for $k \geq \bar{K}$, $w^{(k+1)}_i + y_i^{(k)}/\rho_i^{(k)} \geq w^{\star}_i + y_i^{\star}/\rho_i^{(k)} - \delta_2 > b_i$, which implies $z_i^{(k+1)} = b_i$. Similar reasoning shows that $z_i^{(k+1)} = a_i$ when $w_i^{\star} = a_i$ and $k \geq \bar{K}$.
\end{proof}

Now we analyze the dynamics of ADMM in the post-identification regime, where the ADMM forward-map is a fixed affine operator, as stipulated by \Cref{thm:active_set_id}.
\\
Note that in the following we will use $\mathbb{A}$ and $\mathbb{I} = \{1,2,\dots,n_c\} \setminus \mathbb{A}$ as indices to denote the corresponding coordinates of $w^{(k)}$ and related quantities.
\begin{theorem}
\label{thm:post_id_dynamics}
Let the assumptions of \Cref{thm:active_set_id} hold. Define
\[
e^{(k)} = w^{(k)}-w^\star,\qquad
d^{(k)} = y^\star-y^{(k)},\qquad
\xi^{(k)} =
\begin{bmatrix}
d_{\mathbb{A}}^{(k)}\\
e_{\mathbb{I}}^{(k)}
\end{bmatrix},
\]
and
\begin{equation}
\label{eq:post_id_D}
D^{(k)} =
\begin{bmatrix}
\bigl(\rho_{\mathbb{A}}^{(k)}\bigr)^{-1} & 0\\
0 & \rho_{\mathbb{I}}^{(k)}
\end{bmatrix}.
\end{equation}
Moreover let $
S = H_{\mathbb{I},\mathbb{I}}
    -H_{\mathbb{I},\mathbb{A}}H_{\mathbb{A},\mathbb{A}}^{-1}
     H_{\mathbb{A},\mathbb{I}}$,
and define
\begin{equation}
\label{eq:post_id_C}
C =
\begin{bmatrix}
H_{\mathbb{A},\mathbb{A}}^{-1}
&
-H_{\mathbb{A},\mathbb{A}}^{-1}H_{\mathbb{A},\mathbb{I}}
\\
H_{\mathbb{I},\mathbb{A}}H_{\mathbb{A},\mathbb{A}}^{-1}
&
S
\end{bmatrix}.
\end{equation}
Then, for $k>\bar K$, $\xi^{(k)}$ evolves according to
\begin{equation}
\label{eq:post_id_reduced_dynamics}
\xi^{(k+1)} = T^{(k)}\xi^{(k)},\qquad
T^{(k)} = \left(I+\bigl(D^{(k)}\bigr)^{-1}C\right)^{-1}.
\end{equation}
\end{theorem}
\begin{proof}
On the $\mathbb{A}$ subspace, because
$z_{\mathbb{A}}^{(k)}=z_{\mathbb{A}}^\star
=z_{\mathbb{A}}^{(k+1)}$, the $w$-update optimality condition becomes
\[
(Hw^{(k+1)})_{\mathbb{A}}+g_{\mathbb{A}}
+y_{\mathbb{A}}^{(k+1)}=0.
\]
Since
$(Hw^\star)_{\mathbb{A}}+g_{\mathbb{A}}+y_{\mathbb{A}}^\star=0$,
we can write
\[
(He^{(k+1)})_{\mathbb{A}}=d_{\mathbb{A}}^{(k+1)},
\]
or equivalently
\begin{equation}
\label{eq:eA_from_xi}
e_{\mathbb{A}}^{(k+1)}
=
H_{\mathbb{A},\mathbb{A}}^{-1}d_{\mathbb{A}}^{(k+1)}
-H_{\mathbb{A},\mathbb{A}}^{-1}
 H_{\mathbb{A},\mathbb{I}}e_{\mathbb{I}}^{(k+1)}.
\end{equation}
Using again the fact that
$z_{\mathbb{A}}^{(k+1)}=z_{\mathbb{A}}^\star$
and the expression for the $y$-update, we get
\[
d_{\mathbb{A}}^{(k+1)}
=
d_{\mathbb{A}}^{(k)}
-\rho_{\mathbb{A}}^{(k)}e_{\mathbb{A}}^{(k+1)}.
\]
Substituting \eqref{eq:eA_from_xi} gives
\begin{equation}
\label{eq:dA_reduced_dynamics}
d_{\mathbb{A}}^{(k+1)}
+\rho_{\mathbb{A}}^{(k)}
 H_{\mathbb{A},\mathbb{A}}^{-1}d_{\mathbb{A}}^{(k+1)}
-\rho_{\mathbb{A}}^{(k)}
 H_{\mathbb{A},\mathbb{A}}^{-1}H_{\mathbb{A},\mathbb{I}}
 e_{\mathbb{I}}^{(k+1)}
=
d_{\mathbb{A}}^{(k)}.
\end{equation}

Now, because $z_{\mathbb{I}}^{(k)}\in(a_{\mathbb{I}},b_{\mathbb{I}})$
for $k\geq\bar K$, we have $y_{\mathbb{I}}^{(k)}=0$ and
$w_{\mathbb{I}}^{(k)}=z_{\mathbb{I}}^{(k)}$ for $k>\bar K$.
We can therefore rewrite the $w_{\mathbb{I}}$-update as
\[
(Hw^{(k+1)})_{\mathbb{I}}+g_{\mathbb{I}}
+\rho_{\mathbb{I}}^{(k)}
 \left(w_{\mathbb{I}}^{(k+1)}-w_{\mathbb{I}}^{(k)}\right)=0.
\]
Observing that $y_{\mathbb{I}}^\star=0$ and
$(Hw^\star)_{\mathbb{I}}+g_{\mathbb{I}}=0$, we obtain
\[
(He^{(k+1)})_{\mathbb{I}}
+\rho_{\mathbb{I}}^{(k)}e_{\mathbb{I}}^{(k+1)}
=
\rho_{\mathbb{I}}^{(k)}e_{\mathbb{I}}^{(k)}.
\]
Using \eqref{eq:eA_from_xi}, this can be further rewritten as
\begin{equation}
\label{eq:eI_reduced_dynamics}
H_{\mathbb{I},\mathbb{A}}H_{\mathbb{A},\mathbb{A}}^{-1}
d_{\mathbb{A}}^{(k+1)}
+Se_{\mathbb{I}}^{(k+1)}
+\rho_{\mathbb{I}}^{(k)}e_{\mathbb{I}}^{(k+1)}
=
\rho_{\mathbb{I}}^{(k)}e_{\mathbb{I}}^{(k)}.
\end{equation}
Recalling the definitions of $\xi^{(k)}$, $C$, and $D^{(k)}$,
\Cref{eq:dA_reduced_dynamics,eq:eI_reduced_dynamics} give
\[
\left(I+\bigl(D^{(k)}\bigr)^{-1}C\right)\xi^{(k+1)}
=\xi^{(k)},
\]
which proves the claim.
\end{proof}

Next, we prove that, in the post-identification regime, the time-varying
metric
\[
V^{(k)}
=
\|(z^{(k)},u^{(k)})-(z^\star,u^\star)\|_{\rho^{(k)}}
\]
can be expressed entirely in terms of the reduced state $\xi^{(k)}$.

\begin{proposition}
\label{prop:post_id_lyapunov}
For $k>\bar K$, under the assumptions of \Cref{thm:active_set_id}, we have
\begin{equation}
\label{eq:V_reduced}
V^{(k)}=\|\xi^{(k)}\|_{D^{(k)}}.
\end{equation}
\end{proposition}
\begin{proof}
By definition,
\[
\begin{aligned}
\bigl(V^{(k)}\bigr)^2
=
\|z^{(k)}-z^\star\|_{\rho^{(k)}}^2
+
\|u^{(k)}-u^\star\|_{\rho^{(k)}}^2
=
\|z^{(k)}-z^\star
\|_{\rho^{(k)}}^2
+
\|y^{(k)}-y^\star
\|_{(\rho^{(k)})^{-1}}^2.
\end{aligned}
\]
For $k>\bar K$, we have
$y_{\mathbb{I}}^{(k)}=0=y_{\mathbb{I}}^{\star}$ and
$z_{\mathbb{I}}^\star=w_{\mathbb{I}}^\star$. Hence
\[
\bigl(V^{(k)}\bigr)^2
=
\|e_{\mathbb{I}}^{(k)}\|_{\rho_{\mathbb{I}}^{(k)}}^2
+
\|d_{\mathbb{A}}^{(k)}\|_{(\rho_{\mathbb{A}}^{(k)})^{-1}}^2
=
\|\xi^{(k)}\|_{D^{(k)}}^2.
\]
\end{proof}

When proving global convergence, we saw that $V^{(k)}$ evolves under a
contractive tendency due to the fixed-$\rho$ ADMM dynamics, which fights
against an expansive tendency due to $\rho$ updates. However, this picture
changes once we enter the post-identification regime, where active set aware rules preserve progress across $\rho$ updates.

\begin{theorem}
\label{thm:post_id_metric}
Let the assumptions of \Cref{thm:active_set_id} hold, and suppose that
$\rho^{(k)}$ is updated by an active set aware $\Psi$. Then, for $k>\bar K$,
\begin{equation}
\label{eq:post_id_metric_nonexpansive}
\|\xi^{(k+1)}\|_{D^{(k+1)}}
\leq
\|\xi^{(k+1)}\|_{D^{(k)}}.
\end{equation}
\end{theorem}
\begin{proof}
From \Cref{thm:active_set_id}, the iterates of \Cref{algo:algorithm} are
$\mathbb{A}$-constrained for every $k>\bar K$. Therefore, since $\Psi$ is
active set aware,
\[
\rho_i^{(k+1)}\geq\rho_i^{(k)}\quad\text{for }i\in\mathbb{A},
\qquad
\rho_i^{(k+1)}\leq\rho_i^{(k)}\quad\text{for }i\in\mathbb{I}.
\]
It follows that
\[
\begin{aligned}
\|\xi^{(k+1)}\|_{D^{(k+1)}}^2
&=
\sum_{i\in\mathbb{I}}\rho_i^{(k+1)}
 \left(z_i^{(k+1)}-z_i^\star\right)^2
+
\sum_{i\in\mathbb{A}}\frac{1}{\rho_i^{(k+1)}}
 \left(y_i^{(k+1)}-y_i^\star\right)^2\\
&\leq
\sum_{i\in\mathbb{I}}\rho_i^{(k)}
 \left(z_i^{(k+1)}-z_i^\star\right)^2
+
\sum_{i\in\mathbb{A}}\frac{1}{\rho_i^{(k)}}
 \left(y_i^{(k+1)}-y_i^\star\right)^2\\
&=
\|\xi^{(k+1)}\|_{D^{(k)}}^2.
\end{aligned}
\]
\end{proof}

The previous theorem states that when $\Psi$ is active set aware, once we
enter the post-identification regime, updates to $\rho$ do not cause drift in
$V^{(k)}$. Therefore, $V^{(k)}$ contracts at every iteration. In the next
theorem, we show how this contraction factor is affected by the magnitude of
$\rho$ on the $\mathbb{A}$ and $\mathbb{I}$ subspaces. Define
\[
\underline{\rho}_{\mathbb{A}}^{(k)}
=
\min_{i\in\mathbb{A}}\rho_i^{(k)},
\qquad
\overline{\rho}_{\mathbb{I}}^{(k)}
=
\max_{i\in\mathbb{I}}\rho_i^{(k)}.
\]

\begin{theorem}
\label{thm:post_id_contraction}
Let the assumptions of \Cref{thm:active_set_id} hold, and suppose that
$\rho^{(k)}$ is updated by an active set aware $\Psi$. Then, for $k>\bar K$,
\begin{equation}
\label{eq:post_id_contraction}
V^{(k+1)}\leq\nu^{(k)}V^{(k)},
\end{equation}
where
\begin{equation}
\label{eq:nu_k}
\nu^{(k)}
=
\max\left\{
\frac{M_{\mathbb{A}}}
     {M_{\mathbb{A}}+\underline{\rho}_{\mathbb{A}}^{(k)}},
\frac{\overline{\rho}_{\mathbb{I}}^{(k)}}
     {\overline{\rho}_{\mathbb{I}}^{(k)}+m_S}
\right\}<1,
\end{equation}
and
\[
M_{\mathbb{A}}=\max\{s:s\in\sigma(H_{\mathbb{A},\mathbb{A}})\},
\qquad
m_S=\min\{s:s\in\sigma(S)\}.
\]
\end{theorem}
\begin{proof}
We first show that, for $k>\bar K$,
\begin{equation}
\label{eq:fixed_metric_contraction}
\|\xi^{(k+1)}\|_{D^{(k)}}
\leq
\nu^{(k)}
\|\xi^{(k)}\|_{D^{(k)}}.
\end{equation}
For ease of notation, in the remainder of this proof we drop the iteration
superscript and use the superscript $+$ to denote quantities after one
iteration. From \Cref{thm:post_id_dynamics},
\[
\xi^+=\left(I+D^{-1}C\right)^{-1}\xi.
\]
Consequently,
\begin{align}
\|\xi^+\|_D
&=
\|D^{1/2}\left(I+D^{-1}C\right)^{-1}\xi\|\notag\\
&=
\|\left(I+D^{-1/2}CD^{-1/2}\right)^{-1}
D^{1/2}\xi\|\notag\\
&\leq\frac{1}{h}\|D^{1/2}\xi\|
=
\frac{1}{h}\|\xi\|_D,
\label{eq:h_bound}
\end{align}
where $h$ is the minimum singular value of
$I+D^{-1/2}CD^{-1/2}$. For every $p\neq0$, the Cauchy--Schwarz inequality gives
\[
\begin{aligned}
\|\left(I+D^{-1/2}CD^{-1/2}\right)p\|\|p\|
&\geq
p^\top\left(I+D^{-1/2}CD^{-1/2}\right)p\\
&=
\|p\|^2
+
p^\top D^{-1/2}\frac{C+C^\top}{2}D^{-1/2}p\\
&=
\|p\|^2
+
p_{\mathbb{A}}^\top
 \rho_{\mathbb{A}}^{1/2}H_{\mathbb{A},\mathbb{A}}^{-1}
 \rho_{\mathbb{A}}^{1/2}p_{\mathbb{A}}\\
&\qquad
+
p_{\mathbb{I}}^\top
 \rho_{\mathbb{I}}^{-1/2}S\rho_{\mathbb{I}}^{-1/2}
 p_{\mathbb{I}}.
\end{aligned}
\]
The smallest eigenvalues of the two matrices in the last two terms are
bounded below by
$\underline{\rho}_{\mathbb{A}}/M_{\mathbb{A}}$ and
$m_S/\overline{\rho}_{\mathbb{I}}$, respectively. Therefore,
\[
\begin{aligned}
\|\left(I+D^{-1/2}CD^{-1/2}\right)p\|\|p\|
\geq
\|p\|^2
\min\left\{
\frac{M_{\mathbb{A}}+\underline{\rho}_{\mathbb{A}}}{M_{\mathbb{A}}},
\frac{\overline{\rho}_{\mathbb{I}}+m_S}{\overline{\rho}_{\mathbb{I}}}
\right\}.
\end{aligned}
\]
It follows that
\[
\frac{1}{h}
\leq
\max\left\{
\frac{M_{\mathbb{A}}}
     {M_{\mathbb{A}}+\underline{\rho}_{\mathbb{A}}},
\frac{\overline{\rho}_{\mathbb{I}}}
     {\overline{\rho}_{\mathbb{I}}+m_S}
\right\}
=\nu.
\]
Together with \eqref{eq:h_bound}, this proves
\eqref{eq:fixed_metric_contraction}. The claim now follows from
\Cref{prop:post_id_lyapunov,thm:post_id_metric}.
\end{proof}

This is where the benefit of per-constraint $\rho$-adaptive rules becomes
absolutely clear: by increasing the penalties associated with active
constraints and decreasing the remaining ones, we are able to shrink the
contraction factor in \Cref{thm:post_id_contraction}. In order to make a statement about the convergence behavior of the algorithm in Euclidean space, we observe that the metric associated to $V^{(k)}$ eventually stabilizes. This is particularly clear for a strongly active set aware $\Psi$.

\begin{theorem}
\label{thm:strong_post_id_contraction}
Let the assumptions of \Cref{thm:active_set_id} hold, and let $\Psi$ be
strongly active set aware. Then there exists $\bar K'>\bar K$ such that, for
$k>\bar K'$,
\begin{equation}
\label{eq:strong_V_contraction}
V^{(k)}
=
\|\xi^{(k)}\|_{D^\infty},
\qquad
V^{(k+1)}\leq\nu^\star V^{(k)},
\end{equation}
where
\[
D^\infty
=
\begin{bmatrix}
\overline{\rho}^{-1}I & 0\\
0 & \underline{\rho}I
\end{bmatrix},
\qquad
\nu^\star
=
\max\left\{
\frac{\underline{\rho}}{\underline{\rho}+m_S},
\frac{M_{\mathbb{A}}}{M_{\mathbb{A}}+\overline{\rho}}
\right\}.
\]
\end{theorem}
\begin{proof}
By the definition of strong active set awareness, because the ADMM iterates
are forever $\mathbb{A}$-constrained for $k>\bar K$, there exists
$\bar K'>\bar K$ such that, for $k>\bar K'$,
\[
\rho_i^{(k)}
=
\begin{cases}
\overline{\rho}, & i\in\mathbb{A},\\
\underline{\rho}, & i\in\mathbb{I}.
\end{cases}
\]
Thus $D^{(k)}=D^\infty$ for every $k>\bar K'$. The claim follows by applying
\Cref{prop:post_id_lyapunov,thm:post_id_contraction}.
\end{proof}

\begin{theorem}
\label{thm:convergence_rate}
Let the assumptions of \Cref{thm:strong_post_id_contraction} hold. Then
$w^{(k)}$ converges R-linearly to $w^\star$ in Euclidean space, with
convergence factor $\nu^\star$. More specifically, there exist $C>0$ and
$K_0>0$ such that, for $k\geq K_0$,
\[
\|w^{(k)}-w^\star\|
\leq
C\left(\nu^\star\right)^{k-K_0}.
\]
\end{theorem}
\begin{proof}
By \Cref{thm:strong_post_id_contraction}, $\xi^{(k)}$ converges linearly to
zero with respect to the $D^\infty$-norm. Moreover,
\eqref{eq:eA_from_xi} shows that $e^{(k)} = w^{(k)}-w^\star$ is given by a fixed linear
function of $\xi^{(k)}$. The claim then follows from equivalence of norms in
finite-dimensional space.

\end{proof}

\begin{remark}
Notice how the convergence rate in \Cref{thm:convergence_rate} can be made
arbitrarily small by increasing $\overline{\rho}$ and decreasing
$\underline{\rho}$. This is a clear advantage of per-constraint update rules
over their scalar counterparts. Indeed, we may evaluate the best convergence
rate achievable by a scalar $\Psi$ by optimizing the contraction factor in
\Cref{thm:post_id_contraction} with respect to
$\rho=\varrho I$. A straightforward calculation reveals that the minimum
contraction factor is obtained when
\[
\nu(\varrho)
=
\frac{\varrho}{\varrho+m_S}
=
\frac{M_{\mathbb{A}}}{\varrho+M_{\mathbb{A}}},
\qquad
\varrho=\sqrt{m_SM_{\mathbb{A}}} \,,
\]
which in turn gives
\begin{equation}
\label{eq:active_set_scalar_rate}
\nu(\varrho)
=
\frac{\sqrt{M_{\mathbb{A}}}}
     {\sqrt{M_{\mathbb{A}}}+\sqrt{m_S}}.
\end{equation}
\end{remark}

\begin{remark}
The convergence rate in \eqref{eq:active_set_scalar_rate} is in general
better than the smallest rate that can be guaranteed by the $\varrho$-selection rule proposed
in~\cite{optimal_rho}, which evaluates to
\[
\frac{\sqrt{M}}{\sqrt{M}+\sqrt{m}} \geq \frac{1}{2},
\qquad
M=\max\{s:s\in\sigma(H)\},\quad
m=\min\{s:s\in\sigma(H)\}.
\]
This is because \eqref{eq:active_set_scalar_rate} requires knowledge of the
active set at the solution, which of course is not available in practice.
However, the bound on the convergence rate from~\cite{optimal_rho} can be
retrieved by overestimating the contraction factor in
\Cref{thm:post_id_contraction}. Indeed,
\[
\begin{aligned}
\nu
&=
\max\left\{
\frac{\overline{\rho}_{\mathbb{I}}}
     {\overline{\rho}_{\mathbb{I}}+m_S},
\frac{M_{\mathbb{A}}}
     {M_{\mathbb{A}}+\underline{\rho}_{\mathbb{A}}}
\right\}\\
&\leq
\max\left\{
\frac{\overline{\rho}_{\mathbb{I}}}
     {\overline{\rho}_{\mathbb{I}}+m},
\frac{M}{M+\underline{\rho}_{\mathbb{A}}}
\right\}
=:\nu'.
\end{aligned}
\]
If we optimize $\nu'$ with respect to a scalar $\rho=\varrho I$, we obtain
$\varrho=\sqrt{Mm}$, which is exactly the optimal penalty of~\cite{optimal_rho}, and the corresponding $\nu'$ is indeed $\sqrt{M} / (\sqrt{M}+\sqrt{m})$.
\end{remark}
\begin{remark}
The relaxed convergence factor of the previous remark
\begin{equation}
\label{eq:relaxed_factor}
\nu' = \max\left\{\frac{M}{M + \overline{\rho}},\, \frac{\underline{\rho}}{\underline{\rho} + m}\right\}
\end{equation}
might also be used to determine the order of magnitude of $\underline{\rho}$ and $\overline{\rho}$. Indeed, suppose that we wish to upper bound the convergence rate by $\bar{\nu} = (1 + a)^{-1}$, $a>0$. Then Equation~\eqref{eq:relaxed_factor} gives
\[
\underline{\rho} \leq \frac{m}{a} \,, \quad \overline{\rho} \geq M a \,.
\]
Therefore the ratio between the extremes of the $\rho$-clipping interval scales with the condition number $\kappa(H)$. Indeed, when $a\geq\kappa(H)^{-\frac{1}{2}}$, setting $\underline{\rho}$ and $\overline{\rho}$ to the respective lower and upper bounds above gives 
\[
\frac{\overline{\rho}}{\underline{\rho}} = a^2 \kappa(H) \,.
\]
However, while this selection strategy is conceptually useful, in practice it should be used carefully. Indeed~\Cref{thm:global_convergence}, as well as the proof of~\Cref{thm:active_set_id} suggest that extreme values of $\overline{\rho}$ and $\underline{\rho}$ may destabilize the algorithm during the transient.
\end{remark}

Using the fact that $\rho^{(k)}$ stabilizes asymptotically when $\Psi$ is active set aware, we can state slightly weaker convergence results for the case when we do not require strong active set awareness. Also here we obtain R-linear convergence in Euclidean norm.

\begin{theorem}
\label{thm:weak_convergence_rate}
Let the assumptions of \Cref{thm:active_set_id} hold, and let $\Psi$ be active
set aware. Then there exist
\[
\underline{\rho} I \preceq \rho^{(\infty)} \preceq \overline{\rho} I\,\quad
D^\infty
=
\begin{bmatrix}
(\rho_{\mathbb{A}}^\infty)^{-1} & 0\\
0 & \rho_{\mathbb{I}}^\infty
\end{bmatrix}
\]
such that
\begin{equation}
\label{eq:weak_asymptotic_contraction}
\limsup_{k\to\infty}
\frac{\|\xi^{(k+1)}\|_{D^\infty}}
     {\|\xi^{(k)}\|_{D^\infty}}
\leq\nu^\infty,
\end{equation}
where
\[
\nu^\infty
=
\max\left\{
\frac{M_{\mathbb{A}}}
     {M_{\mathbb{A}}+\underline{\rho}_{\mathbb{A}}^\infty},
\frac{\overline{\rho}_{\mathbb{I}}^\infty}
     {\overline{\rho}_{\mathbb{I}}^\infty+m_S}
\right\},
\]
with
\[
\underline{\rho}_{\mathbb{A}}^\infty
=
\min_{i\in\mathbb{A}}\rho_i^\infty,
\qquad
\overline{\rho}_{\mathbb{I}}^\infty
=
\max_{i\in\mathbb{I}}\rho_i^\infty.
\]
Moreover, in Euclidean norm, $w^{(k)}$ converges R-linearly to $w^\star$ with
rate $q$, for any $\nu^\infty<q<1$.
\end{theorem}
\begin{proof}
Because the ADMM iterates are $\mathbb{A}$-constrained for every
$k>\bar K$ and $\Psi$ is active set aware,
\Cref{prop:rho_convergence} gives
\[
\rho^{(k)}\to\rho^\infty,
\qquad
\underline{\rho}I\preceq\rho^\infty\preceq\overline{\rho}I.
\]
Moreover, by the definition of active set awareness, for all $k>\bar K$,
\[
\rho_i^\infty\geq\rho_i^{(k)}
\quad\text{for }i\in\mathbb{A},
\qquad
\rho_i^\infty\leq\rho_i^{(k)}
\quad\text{for }i\in\mathbb{I}.
\]
Therefore $D^\infty\preceq D^{(k)}$, and
\begin{equation}
\label{eq:nu_delta_contraction}
\begin{aligned}
\|\xi^{(k+1)}\|_{D^\infty}
&\leq
\|\xi^{(k+1)}\|_{D^{(k)}}\\
&\leq
\nu^{(k)}\|\xi^{(k)}\|_{D^{(k)}}\\
&\leq
\nu^{(k)}\delta^{(k)}
\|\xi^{(k)}\|_{D^\infty},
\end{aligned}
\end{equation}
where $\delta^{(k)} \geq 1$
is the metric-conversion factor between
$\|\cdot\|_{D^{(k)}}$ and $\|\cdot\|_{D^\infty}$.
Since $D^{(k)}\to D^\infty$, we have $\delta^{(k)}\to1$, while
\Cref{eq:nu_k} gives $\nu^{(k)}\to\nu^\infty$. Inequality~\eqref{eq:nu_delta_contraction} then implies~\eqref{eq:weak_asymptotic_contraction}.

Convergence of $\nu^{(k)} \delta^{(k)}$ to $\nu^{\infty}$ implies that for every $q$ such that $\nu^\infty<q<1$, there exists $K_q$
such that, for all $k>K_q$,
\[
\|\xi^{(k+1)}\|_{D^\infty}
\leq
q\|\xi^{(k)}\|_{D^\infty}.
\]
This implies R-linear convergence in Euclidean space, with rate $q$, because
$w^{(k)}-w^\star$ is a fixed linear function of $\xi^{(k)}$ by
\eqref{eq:eA_from_xi}.
\end{proof}
The difference between \Cref{thm:convergence_rate} and \Cref{thm:weak_convergence_rate} is mostly technical. In practice, a well-crafted $\Psi$ that is only weakly active set aware will showcase convergence behavior that is similar to that of a strongly active set aware rule. This is observed clearly in our numerical experiments, where we show that among the rules proposed in \Cref{sec:per_constraint_adaptation_examples}, $\Psi_1$ often converges faster than $\Psi_2$, while being only weakly active set aware.

\subsection{Beyond box-constrained QPs}
\label{sec:beyond_box_constrained}
We now extend the previous analysis to QPs of the form
\begin{equation}
\begin{aligned}
    \minimize_w &\quad \frac{1}{2} w^{\top} H w + g^{\top} w\\
    \text{subject to} &\quad a \leq Gw \leq b 
\end{aligned}
\end{equation}
where $G \in \mathbb{R}^{n_c\times n_w}$ is full row-rank and $H \succ 0$. The argument is a reduction to the box-constrained case, with the Hessian replaced by
\[
Q = (GH^{-1}G^{\top})^{-1}.
\]
For the global analysis, we write
\[
m' = \min\{s \in \sigma(Q)\}, \quad M' = \max\{s \in \sigma(Q)\} \,,
\]
while the post-identification rate will depend on the active principal block of $Q$ and its Schur complement. We use properness of $\Psi$ to ensure that changing coordinates in $w$ does not change the sequence of penalty updates.

Here we only generalize \Cref{thm:convergence_rate}, which applies to strongly active set aware rules, however through a similar argument one can also generalize the more broad result of \Cref{thm:weak_convergence_rate}.

\begin{theorem}
\label{thm:G2box_constrained}
Assume that $G$ is full row-rank and that $\Psi$ is proper. Then there exists an invertible matrix $A$ such that, after the change of variables $w=A\bar{w}$, $\bar{w}=(x,\theta)$ with $x\in\mathbb{R}^{n_c}$, the sequences $x^{(k)}$, $z^{(k)}$, $y^{(k)}$, $\rho^{(k)}$ generated by~\Cref{algo:algorithm} coincide with the iterates generated by the same algorithm on the box-constrained QP
\[
\begin{aligned}
    \minimize_{x} &\quad \frac{1}{2} x^{\top} Q x + q^{\top} x \\
    \text{subject to} &\quad a \leq x \leq b\,,
\end{aligned}
\]
where 
\[
Q = (GH^{-1}G^{\top})^{-1}, \qquad q = Q G H^{-1} g.
\]
In addition, $\theta^{(k)} = \theta^{\star}$ for all $k\geq 1$.
\end{theorem}
\begin{proof}
Let $B=H^{-1}G^{\top}Q$, and let the columns of $N$ form a basis of $\ker(G)$. The matrix
\[
A=\begin{bmatrix}B & N\end{bmatrix}
\]
is invertible. In fact, if $B\alpha_B+N\alpha_N=0$, multiplying by $G$ gives $\alpha_B=GB\alpha_B=0$, and then $\alpha_N=0$. Moreover,
\[
\begin{aligned}
GA = \begin{bmatrix} I & 0\end{bmatrix}, \;
A^{\top}HA =
\begin{bmatrix}
Q & 0 \\
0 & N^{\top}HN
\end{bmatrix},\;
A^{\top}g =
\begin{bmatrix}
q \\
N^{\top}g
\end{bmatrix}.
\end{aligned}
\]
Thus, in the new coordinates, the $w$-update decouples as
\[
\begin{aligned}
    x^{(k+1)} &= - (Q + \rho^{(k)})^{-1}(q + y^{(k)} - \rho^{(k)} z^{(k)}) \\
    \theta^{(k+1)} &= -(N^{\top}HN)^{-1}N^{\top}g = \theta^{\star}.
\end{aligned}
\]
Since $GA\bar{w}=x$, the remaining updates are
\[
\begin{aligned}
z^{(k+1)} &= \Pi_{[a, b]}\left(x^{(k+1)} + (\rho^{(k)})^{-1} y^{(k)} \right), \\
y^{(k+1)} &= y^{(k)} + \rho^{(k)}(x^{(k+1)} - z^{(k+1)}),
\end{aligned}
\]
which are exactly the ADMM updates for the reduced problem. Properness of $\Psi$ ensures that the same $\rho$ updates are generated before and after the change of basis.
\end{proof}

\begin{theorem}
\label{thm:GG_rate}
Let $G$ in Problem~\eqref{eq:qp_general} be full row-rank. Assume that $\Psi$ is proper, bounded and strongly active set aware. Furthermore, assume that $\underline{\rho} I \preceq \rho^{(0)} \preceq \overline{\rho} I$ and $K$ is chosen as in \Cref{thm:global_convergence}, where $q^{\star}$ is defined in terms of $Q$,
and let strict complementarity hold at $w^{\star},y^{\star}$. Then there exist $K_0 > 0$ and $C > 0$, such that for $k\geq K_0$ the iterates generated by \Cref{algo:algorithm}
satisfy
\[
\|w^{(k)} - w^{\star}\| \leq C (\nu^{\star})^{k-K_0}, \quad
\nu^{\star} = \max\left\{
\frac{M_{\mathbb{A}}'}{M_{\mathbb{A}}' + \overline{\rho}}\,,
\frac{\underline{\rho}}{\underline{\rho} + m_S'}
\right\},
\]
where
\[
\begin{aligned}
M_{\mathbb{A}}'
&= \max\{s:s\in\sigma(Q_{\mathbb{A},\mathbb{A}})\},\\
S'
&=Q_{\mathbb{I},\mathbb{I}}
-Q_{\mathbb{I},\mathbb{A}}Q_{\mathbb{A},\mathbb{A}}^{-1}
 Q_{\mathbb{A},\mathbb{I}},\\
m_S'&=\min\{s:s\in\sigma(S')\}.
\end{aligned}
\]
\end{theorem}
\begin{proof}
By \Cref{thm:G2box_constrained}, the only nontrivial dynamics in the transformed coordinates are those of the reduced box-constrained QP with Hessian $Q$. Applying \Cref{thm:convergence_rate} to that problem gives
\[
\|x^{(k)} - x^{\star}\| \leq C (\nu^{\star})^{k-K_0} \,
\]
with $K_0$, $C$ and $\nu^{\star}$ as in the claim.
Since $\theta^{(k)}=\theta^{\star}$ and $w=A(x,\theta)$ with $A$ fixed and invertible, the same rate holds in the original coordinates.
\end{proof}
\begin{remark}
Just like in the box-constrained case, setting
$\underline{\rho}=\overline{\rho}=\varrho$ and optimizing the
post-identification rate gives the active set dependent scalar parameter
\[
\varrho = \sqrt{m_S'M_{\mathbb{A}}'}.
\]
Since $M_{\mathbb{A}}'\leq M'$ and $m_S'\geq m'$, the active set independent
relaxation of the rate is obtained by replacing $M_{\mathbb{A}}'$ and $m_S'$
with $M'$ and $m'$, respectively. Optimizing this relaxed bound recovers the optimal parameter from~\cite{optimal_rho}
\[
\varrho^\star=\sqrt{m'M'}
=\left(\sqrt{\lambda_{\min}(GH^{-1}G^{\top})
\lambda_{\max}(GH^{-1}G^{\top})}\right)^{-1}.
\]
\end{remark}

\section{Numerical experiments}
\label{sec:numerical_experiments}

In this section, we present numerical experiments that confirm the favorable properties of per-constraint $\rho$ adaptation: the method identifies the active constraints in finite time, after which it converges rapidly to a high-accuracy solution. Here we illustrate these properties on a few examples, and then test whether the update rules remain favorable across a wide range of QPs, many of which fall outside the assumptions of our analysis. On Optimal Control Problems (OCP), the proposed rules converge faster and more reliably than scalar $\rho$-adaptive ADMM. On the challenging Maros--M{\'e}sz{\'a}ros set, the resulting solver is competitive with state-of-the-art QP solvers, even on problems that violate our assumptions. We begin by describing the solver used in the experiments.

\subsection{Solver implementation}
\label{sec:solver_implementation}

\Cref{algo:algorithm} applies directly to any QP of the form~\eqref{eq:qp_general}, regardless of the rank of $G$. The only modification needed for a practical solver concerns the assumption on positive definiteness of $H$. When $H$ is singular, the $w$-update in~\eqref{eq:admm_iters_general} may not be uniquely defined. Many QPs of practical interest have singular $H$, including the majority of those in the Maros--M{\'e}sz{\'a}ros benchmark. Following the approach used in OSQP~\cite{osqp}, we handle this by introducing an additional splitting variable $\tilde{w}$ and reformulating~\eqref{eq:qp_general} as
\begin{equation}
\label{eq:qp_modified}
\begin{aligned}
    \minimize_{w, \tilde{w}, z} &\quad \frac{1}{2} w^{\top}Hw + g^{\top} w + \mathcal{I}_{[a, b]}(z) \\
    \text{subject to:} &\quad Gw = z \\
    &\quad w = \tilde{w}
\end{aligned}
\end{equation}
Applying ADMM to this formulation, the dual variable associated with $w = \tilde{w}$ vanishes after the first iteration, while $\tilde{w}^{(k)}$ equals $w^{(k)}$ delayed by one step. The iterates therefore differ from~\eqref{eq:admm_iters_general} only in the $w$-update, which gains a proximal term
\begin{equation}
\label{eq:w_update}
    w^{(k+1)} = -P_{\rho}^{-1} \left(g - r w^{(k)} + G^{\top}(y^{(k)} - \rho z^{(k)})\right)
\end{equation}
where $P_{\rho} = H + r I + G^{\top} \rho G$, $r>0$. Because $P_{\rho}$ is always invertible, the $w$-update is well defined at negligible additional cost. At a fixed point the proximal term vanishes, so the solutions of~\eqref{eq:qp_modified} are in one-to-one correspondence with those of~\eqref{eq:qp_general}. Our convergence analysis in \Cref{sec:theoretical_analysis} does not cover this modified iteration, because the Hessian of~\eqref{eq:qp_modified} remains singular. In practice, however, \Cref{algo:algorithm} with~\eqref{eq:w_update} solves QPs with singular $H$ reliably.

By default we implement \Cref{algo:algorithm} with update rule $\Psi_1$ from \Cref{sec:per_constraint_adaptation_examples}, although we report results for both $\Psi_1$ and $\Psi_2$. The default parameters for $\Psi_1$ are $\eta = 10^{-9}$, $\alpha = 0.5$, $\overline{\rho} = 10^6$ and $\underline{\rho} = 10^{-6}$, while those of $\Psi_2$ are $\mu = 10$, $\overline{\rho} = 10^6$, $\underline{\rho} = 10^{-6}$. In both cases we update $\rho$ every $K = 10$ iterations. When $H$ is singular, we set $r = 5 \cdot 10^{-2}$. Both update rules require $\Theta(n_c)$ flops and memory accesses per update. An advantage of choosing $\alpha = 0.5$ is that $\Psi_1$ can then be evaluated using only square root and inverse square-root operations, avoiding all floating-point divisions. On modern hardware, divisions have significantly higher latency than multiplications, so this improves throughput when $n_c$ is large.

The default values of $K$, $\underline{\rho}$, $\overline{\rho}$, $\alpha$ and $\mu$ are chosen empirically rather than from the theory. For this combination of values, the metric expansion factor $\beta$ of \Cref{thm:global_convergence} is $\beta = 6 \ln 10$ for $\Psi_1$ and $\beta = \ln 10$ for $\Psi_2$. Since the uniform contraction factor $q^{\star}$ depends on the condition number of the problem and is often close to one, the sufficient conditions of \Cref{thm:global_convergence} would generally require much larger values of $K$. Nevertheless, this choice has proved reliable on a wide range of QPs, providing an indication that per-constraint adaptation is more robust than our theory currently explains.

As is typical of ADMM algorithms with adaptive $\rho$, the main computational cost of a $\rho$ update is the corresponding update of the factorization used to solve~\eqref{eq:w_update}. Recomputing $P_{\rho}$ and its Cholesky factorization from scratch costs $\Theta(n_w^3 + n_w^2 n_c)$ operations. However, with $\Psi_1$ many components often satisfy $\Psi_1(\rho)_i \approx \rho_i$. In that case one may suppress those changes and use low-rank updates for $P_{\rho}$ and its Cholesky factorization, similarly to what was proposed in~\cite{qpalm}.

\begin{table}[t]
\centering
\caption{Iteration counts for the OCP benchmarks. $\star$ denotes partial convergence, while - denotes lack of convergence.}
\label{tab:mpc_table}
\begin{tabular}{c r r r r r}
\hline
 & $K$ & $\Psi_1$ & $\Psi_2$ & OSQP & SRA \\
\hline
\multirow{6}{*}{\rotatebox{90}{Quadrotor}}
& 1  & \textbf{20}  & 28  & 1067 & - \\
& 5  & \textbf{56}  & 82  & 659  & - \\
& 10 & \textbf{86}  & 137 & 909  & 173 \\
& 15 & \textbf{110} & 142 & 733  & 195 \\
& 20 & \textbf{114} & 145 & 1309 & 237 \\
& 25 & 136 & \textbf{130} & 706 & 197 \\
\hline
\multirow{6}{*}{\rotatebox{90}{\shortstack{Chain of\\masses}}}
& 1  & \textbf{20}  & 29  & 594 & - \\
& 5  & \textbf{53}  & 82  & 569 & $\star$ \\
& 10 & \textbf{91}  & 157 & 572 & - \\
& 15 & \textbf{101} & 200 & 604 & - \\
& 20 & \textbf{150} & 283 & 607 & - \\
& 25 & \textbf{138} & 302 & 574 & - \\
\hline
\multirow{6}{*}{\rotatebox{90}{Aircraft}}
& 1  & \textbf{18} & 26  & $\star$ & - \\
& 5  & \textbf{47} & 53  & $\star$ & 314 \\
& 10 & \textbf{85} & 101 & $\star$ & 270 \\
& 15 & \textbf{78} & 88  & $\star$ & 360 \\
& 20 & \textbf{66} & 69  & $\star$ & 662 \\
& 25 & \textbf{79} & 83  & $\star$ & 576 \\
\hline
\end{tabular}
\end{table}

\subsection{Comparison with other adaptive ADMM schemes} \label{sec:ocp-comparison}
We compare our solver against other adaptive ADMM variants on three linear optimal control problems (OCPs). These problems are relevant to our analysis because, in the condensed formulation where states are eliminated and controls are the only optimization variables, quadratic input penalties yield $H \succ 0$ and if we only have magnitude constraints on the control variables, $G$ is full row-rank. These conditions, which are assumed by the theory in~\Cref{sec:theoretical_analysis}, are satisfied by two of the three benchmarks below.

The three benchmarks are a quadrotor tracking a time-varying reference (Quadrotor), an aircraft tracking a time-varying reference (Aircraft), and a regulation problem for a linearized chain of masses (Chain of masses). Chain of masses and Aircraft are taken from~\cite{ferrau_benchmarks}. All three problems are strictly convex ($H \succ 0$). Quadrotor and Aircraft also have full row-rank $G$, while Chain of masses does not.

Our goal is to compare the convergence behavior of the per-constraint rules $\Psi_1$ and $\Psi_2$ with that of scalar $\rho$-adaptive ADMM. The first baseline is OSQP~\cite{osqp}, whose update rule is closely related to residual balancing~\cite{wholberg_rb}. A known weakness of residual balancing is that it reacts to the ratio of primal and dual residuals, which can be a poor proxy for the optimal penalty. The Spectral Radius Approximation (SRA) heuristic~\cite{sra}, which is our second baseline, was designed to address this by estimating the spectral radius of the ADMM operator and choosing $\rho$ to minimize it. For QPs of the form~\eqref{eq:qp_general}, the SRA update sets every diagonal element of $\rho$ to a common value
\begin{equation}
\label{eq:sra_update}
\begin{aligned}
&\hat{\rho}_i = \begin{cases}
    \frac{\|\Delta y^{(k)}\|}{\|\Delta z^{(k)}\|} &\quad \text{if } \Delta y^{(k)} \neq 0 \text{ and } \Delta z^{(k)} \neq 0 \\
    \tau \rho_i^{(k)} &\quad \text{if } \Delta y^{(k)} \neq 0 \text{ and } \Delta z^{(k)} = 0 \\
    \tau^{-1} \rho_i^{(k)} &\quad \text{if } \Delta y^{(k)} = 0 \text{ and } \Delta z^{(k)} \neq 0 \\
    \rho_i^{(k)} &\quad \text{otherwise}
\end{cases} \\
&\Psi_{SRA}(\rho^{(k)})_i = \Pi_{[\underline{\rho}, \overline{\rho}]}(\hat{\rho}_i) \,,
\end{aligned}
\end{equation}
where $\Delta y^{(k)} = y^{(k+1)} - y^{(k)}$ and $\Delta z^{(k)} = z^{(k+1)} - z^{(k)}$. We choose $\tau = 10$, as suggested in~\cite{sra}, and impose the same penalty bounds $\overline{\rho} = 10^6$, $\underline{\rho} = 10^{-6}$ used for $\Psi_1$ and $\Psi_2$. The original SRA does not clip $\rho$ to a bounded interval, but we add this projection to prevent $\rho$ from growing or decaying without bound.

Since this comparison targets convergence behavior rather than runtime, we implement $\Psi_1$, $\Psi_2$ and $\Psi_{SRA}$ in a common Python solver so that the three methods differ only in the update rule. This isolates the effect of per-constraint adaptation from all other implementation choices. We include OSQP~\cite{osqp} as an additional reference point, using its own update rule and solver logic but matching the $\rho$ update interval $K$ to the other methods in each row of \Cref{tab:mpc_table}.

\begin{figure}[t]
    \centering
    \begin{minipage}[t]{0.485\linewidth}
        \vspace{0pt}
        \centering
        \includegraphics[width=\linewidth]{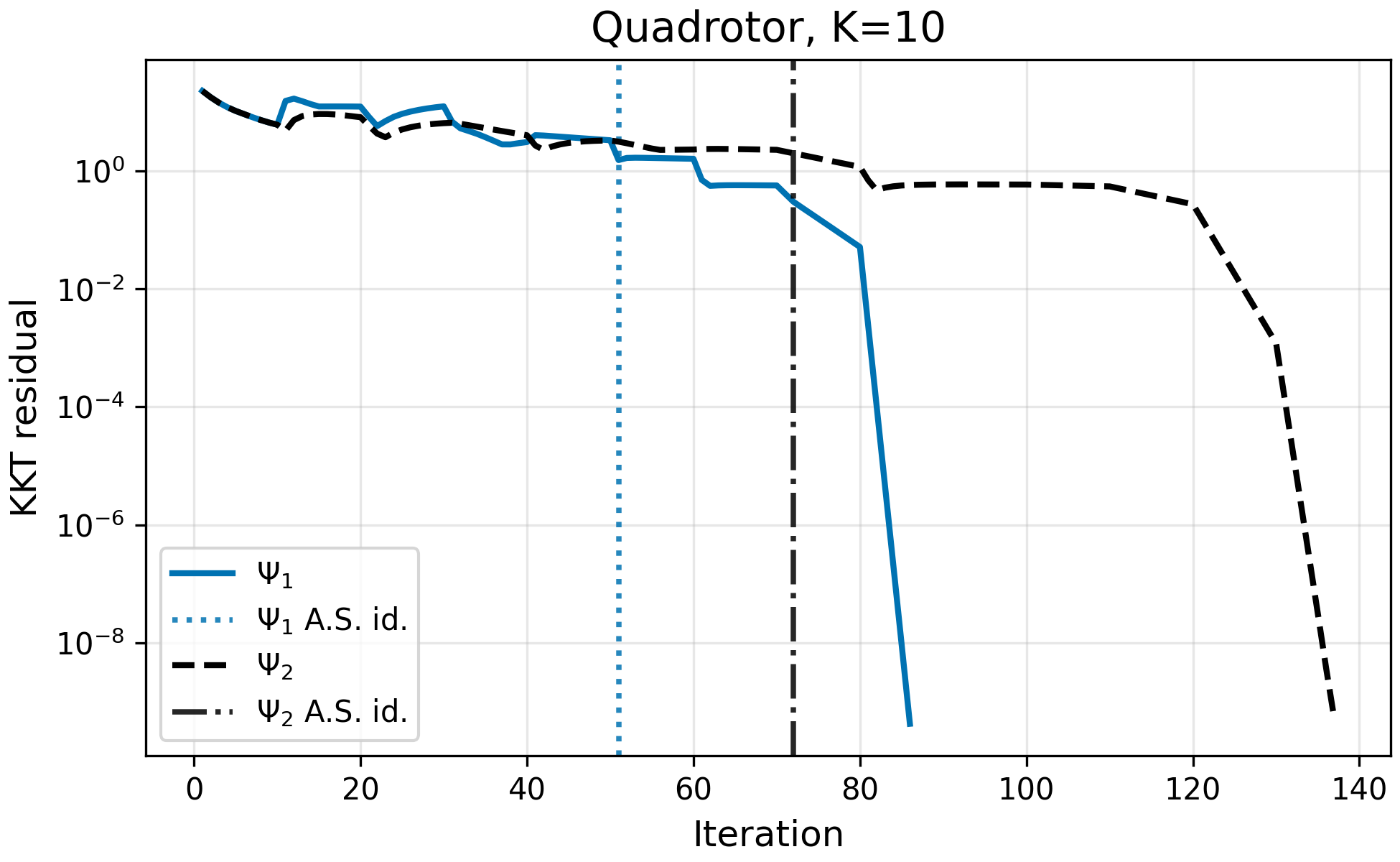}
        \caption{Residual plots for the Quadrotor problem, with $K = 10$. A few $\rho$ updates after active set identification, convergence speed increases dramatically.}
        \label{fig:quadrotor}
    \end{minipage}
    \hfill
    \begin{minipage}[t]{0.485\linewidth}
        \vspace{0pt}
        \centering
        \includegraphics[width=\linewidth]{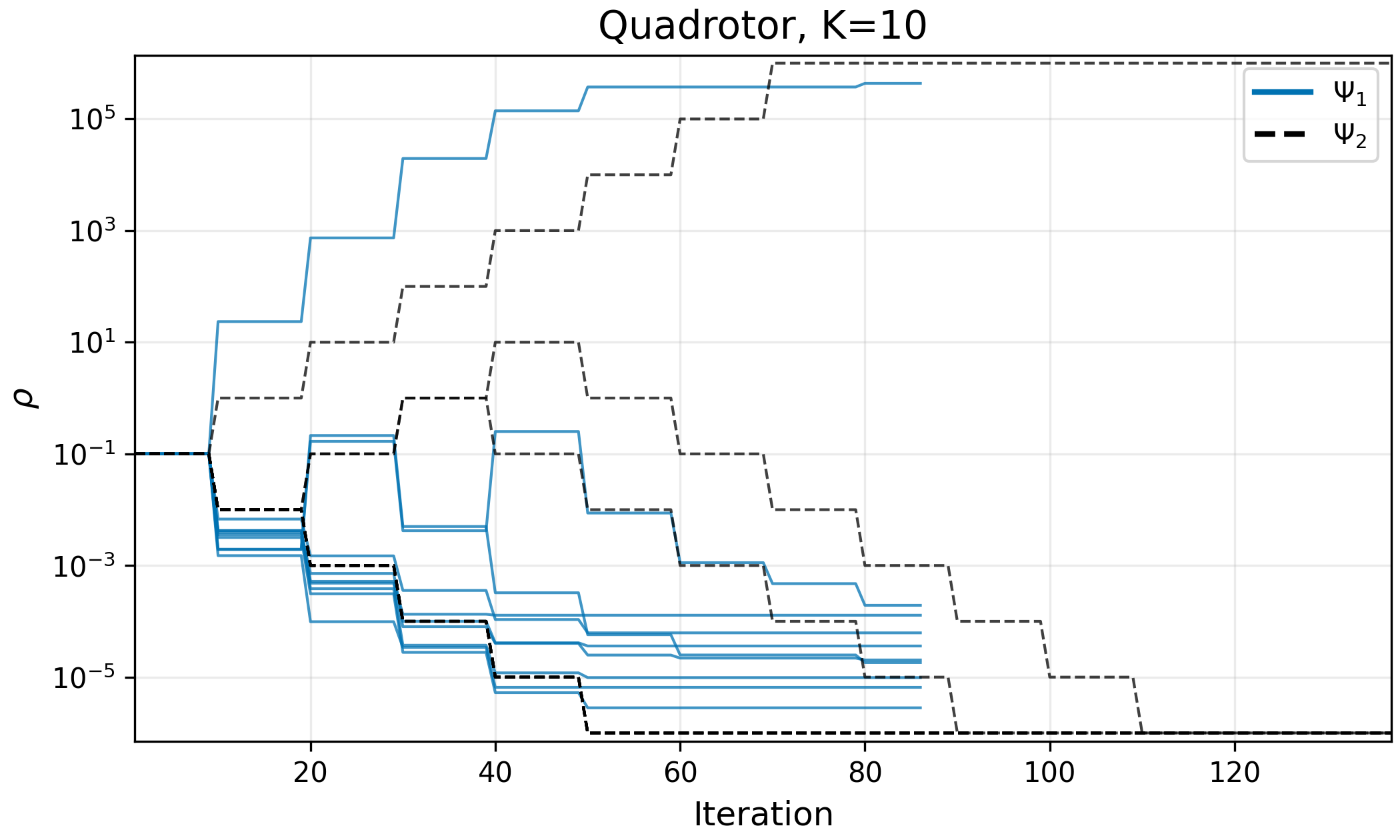}
        \caption{$\rho$ values on Quadrotor for 10 randomly sampled coordinates.}
        \label{fig:rho_dynamics}
    \end{minipage}

    \medskip
    \begin{minipage}{0.58\linewidth}
        \centering
        \includegraphics[width=\linewidth]{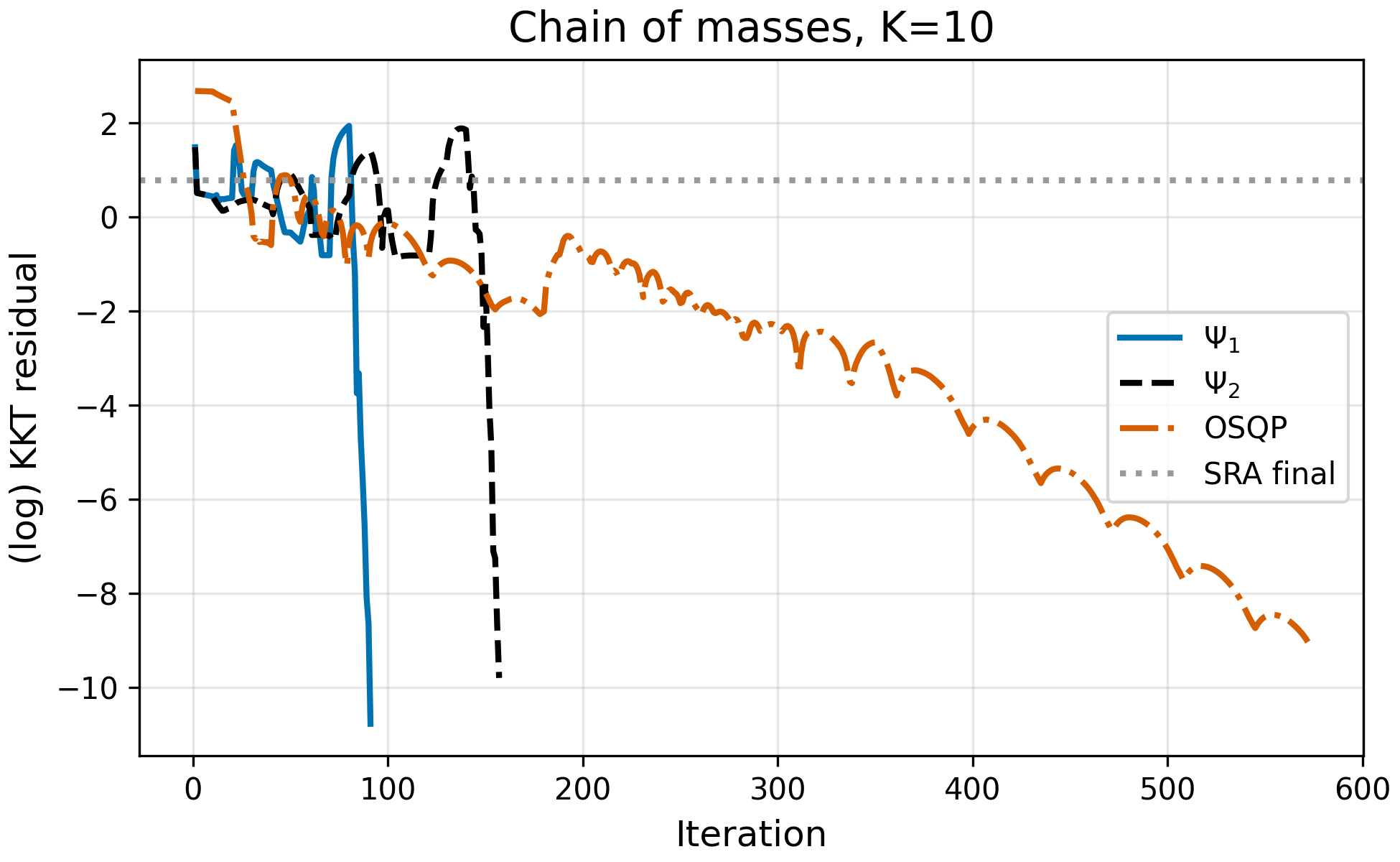}
        \caption{Residual plots for the Chain of masses problem, with $K = 10$.}
        \label{fig:chom}
    \end{minipage}
\end{figure}

Each problem is solved to absolute tolerance $10^{-9}$, for several values of $K$, with a cutoff of 4000 iterations. \Cref{tab:mpc_table} reports iteration counts on all three problems. \Cref{fig:quadrotor,fig:chom} show the KKT residuals for $K = 10$ on Quadrotor and Chain of masses, respectively. Aircraft is omitted for brevity, as it showcases very similar behavior to the other two problems. In \Cref{fig:quadrotor}, we omit the two baselines to illustrate how convergence speed accelerates dramatically a few $\rho$ updates after the correct active set is identified (here $\rho$ is updated every $10$ iterations). In the table, $\star$ marks partial convergence (KKT residual below $10^{-3}$ at the cutoff) and $-$ marks lack of convergence.

The plots show that the proposed $\rho$ update rules exhibit qualitatively different convergence behavior from scalar heuristics. In all cases the residual eventually decreases sharply, spanning several orders of magnitude in a few iterations. For Quadrotor and Aircraft, which satisfy the structural assumptions $H\succ0$ and full row-rank $G$, this is qualitatively consistent with the post-identification dynamics in \Cref{thm:strong_post_id_contraction,thm:weak_convergence_rate}: once the active set is identified, per-constraint updates match the active-inactive pattern and accelerate convergence. The same sharp decrease is observed for Chain of masses, where $G$ is rank-deficient, suggesting that these rules remain effective beyond the class covered by our analysis.

This rapid convergence makes per-constraint adaptation particularly attractive when we require medium to high accuracy. At lower accuracy the advantage can be less significant: on Quadrotor the SRA solver reaches $10^{-2}$ accuracy first.

The comparison also shows that per-constraint $\rho$ adaptation is substantially more reliable than scalar adaptation. With both $\Psi_1$ and $\Psi_2$, our solver converges on all problems and for all update frequencies, whereas OSQP reaches only about $10^{-5}$ accuracy on Aircraft and SRA consistently diverges on Chain of masses. For per-constraint rules, convergence speed is also essentially monotonic in $K$: smaller $K$ generally means fewer iterations. \Cref{thm:global_convergence} guarantees convergence only when $K$ exceeds a problem-dependent threshold, and thus one would expect small $K$ to cause difficulties, but in our experience this often is not the case in practice. Per-constraint rules appear far less sensitive to the $\rho$ update frequency than scalar rules.

The results on these three problems also suggest that $\Psi_1$ is generally more effective than $\Psi_2$. This may appear counter-intuitive, because $\Psi_1$ is only active set aware, so \Cref{thm:weak_convergence_rate} gives it a weaker limiting-rate guarantee than the sharper bound available for the strongly active set aware $\Psi_2$ in \Cref{thm:strong_post_id_contraction}. However, the actual behavior of $\Psi_1$ is close to that of a strongly active set aware rule. Whenever ADMM iterates are $\mathbb{A}$-constrained (\Cref{def:a-constrained}), the primal residual is typically non-zero on the $\mathbb{A}$-subspace while $z^{(k)}_{\mathbb{A}} = z^{(k+1)}_{\mathbb{A}}$, and the opposite holds on $\mathbb{I}$. Until $\eta$-clipping dominates, $\Psi_1$ therefore generates intermediate values $\hat{\rho}_i$ that increase sharply on $\mathbb{A}$ and decrease sharply on $\mathbb{I}$. $\Psi_2$ produces the same directional split, but its multiplicative factor is always $\mu$ or $\mu^{-1}$, regardless of the residual magnitude. $\Psi_1$ can apply a much larger correction in a single step, so it tends to approach the penalty bounds faster. This is visible in \Cref{fig:rho_dynamics}, where several $\rho$ components under $\Psi_2$ lag behind those of $\Psi_1$.

\subsection{Maros--Mészáros problem set}

The OCP benchmarks in \Cref{sec:ocp-comparison} compare $\rho$ update rules inside a common solver. We now ask the question of whether a standard ADMM algorithm, equipped with per-constraint $\rho$ adaptation, can compete with state-of-the-art QP solvers on a challenging and heterogeneous problem set \footnote{code available at \texttt{https://github.com/AlbertoZaupa/siopt-mm}}.

To this end, we use the Maros--M{\'e}sz{\'a}ros benchmark~\cite{maros_meszaros} which contains QPs with widely varying structure, dimension, and sparsity. Most problems have a Hessian that is not positive definite, and $G^{\top}$ always has a non-trivial kernel, so the theoretical assumptions of \Cref{sec:theoretical_analysis} are not satisfied on any problem in this set. The full benchmark contains problems ranging from very small to very large. Since our solver relies on dense linear algebra, we restrict to the $73$ problems with $n_w \leq 1000$ and $n_c \leq 10\,000$. We compare against the active-set solver DAQP~\cite{daqp}, the proximal augmented-Lagrangian solver QPALM~\cite{qpalm}, and OSQP~\cite{osqp}. DAQP and QPALM represent two distinct algorithmic families outside ADMM, while OSQP is the only other ADMM-based solver in the comparison. We do not include SRA here because when running inside the same high-performance implementation as $\Psi_1$, it was only able to solve $31$ problems out of $73$. All experiments were run on a MacBook Air with an M5 Apple Silicon processor.

\begin{figure}[t]
    \centering
    \begin{minipage}[c]{0.57\linewidth}
        \centering
        \includegraphics[width=\linewidth]{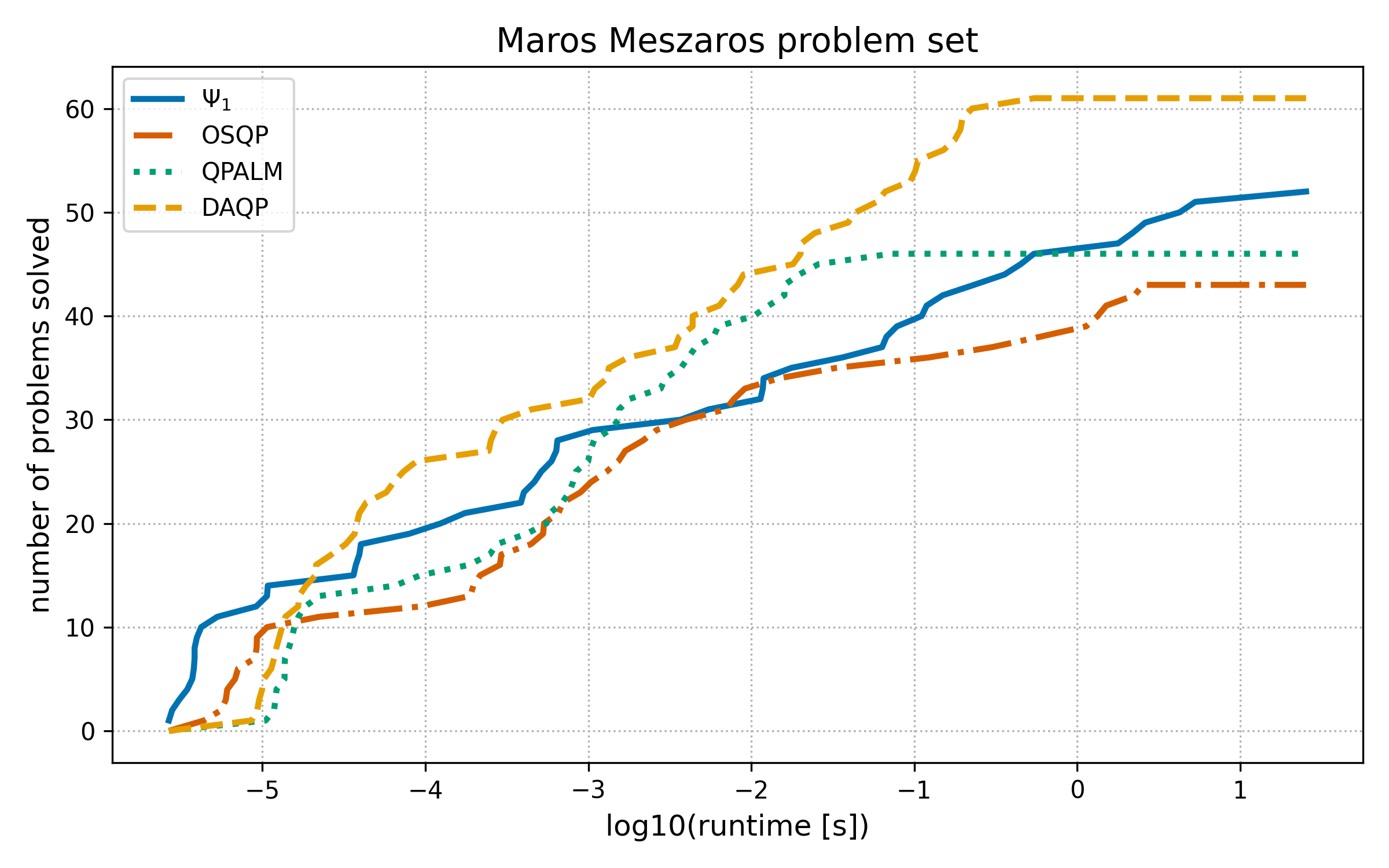}
        \caption{The figure plots runtime budget on the $x$-axis against the number of problems solved within $x$. We compare against a selection of QP solvers on the Maros--Mészáros problem set.}
        \label{fig:mm_solvers_cmp}
    \end{minipage}
    \hfill
    \begin{minipage}[c]{0.40\linewidth}
        \centering
        \captionof{table}{$\Psi_1$ ablation on Maros--Mészáros.}
        \label{tab:mm_ablation}
        \small
        \begin{tabular}{@{}lcc@{}}
            \toprule
            Parameter & Value & \# solved \\
            \midrule
            \multirow{2}{*}{$\overline{\rho}=\underline{\rho}^{-1}$}
                & $10^4$ & $55$ \\
                & $10^8$ & $50$ \\
            \midrule
            \multirow{2}{*}{$\eta$}
                & $10^{-7}$ & $49$ \\
                & $10^{-11}$ & $49$ \\
            \midrule
            \multirow{2}{*}{$K$}
                & $50$ & $52$ \\
                & $100$ & $53$ \\
            \midrule
            \multirow{2}{*}{$\alpha$}
                & $0.25$ & $49$ \\
                & $0.75$ & $50$ \\
            \bottomrule
        \end{tabular}
    \end{minipage}
\end{figure}

Before running our solver we precondition the problem by applying Ruiz equilibration~\cite{ruiz_equilibration}, the same pre-processing step that OSQP and QPALM apply by default. Our theoretical analysis, in particular \Cref{thm:GG_rate}, suggests that constraint preconditioning can be beneficial since the guaranteed convergence rates depend on constraint scaling through the spectrum of $Q=(GH^{-1}G^\top)^{-1}$. That said, while Ruiz equilibration was helpful on a few problems, we found that in practice preconditioning is less critical when we employ per-constraint adaptation. This is not surprising, since per-constraint $\rho$ adaptation can be interpreted as a form of \textit{adaptive constraint scaling}~\cite{wholberg_multiblock}.

\Cref{fig:mm_solvers_cmp} shows the performance profiles for this benchmark, that is, the cumulative number of problems solved as a function of the runtime budget. We use a cutoff of $30$ seconds. Among our update rules, we show only $\Psi_1$, because $\Psi_1$ and $\Psi_2$ performed very similarly on this problem set. The profiles are constructed from median runtimes over $10$ independent solves per problem. The termination tolerance is $10^{-9}$ for all solvers, which are run with default parameters throughout. Of the $73$ problems, our solver converges within the runtime cutoff on $53$, while DAQP, QPALM and OSQP solve $61$, $46$ and $43$, respectively. Increasing the cutoff to $2$ minutes, our solver converges on $3$ more problems and QPALM on $1$ more, while OSQP and DAQP do not solve any additional instances.

Overall DAQP is significantly faster than the other solvers, and manages to obtain a solution for more problems. Our solver however is the second most reliable, while also being competitive with DAQP on a tight runtime budget. In particular it manages to solve $7$ problems more than QPALM and $10$ more than OSQP.

These results are notable because they show that the simple addition of per-constraint $\rho$ adaptation to ADMM yields a quite effective solver. At the same time, the difference in performance with DAQP is significant, suggesting that additional implementation effort and possibly further algorithmic developments would be required in order to obtain a solver on par with the very best. Bridging this performance gap is outside the scope of this paper.

We run a small ablation on some parameters of $\Psi_1$. \Cref{tab:mm_ablation} reports the number of problems solved within the 30 seconds cutoff, for different parameter configurations. Note that in each run a single parameter is changed (the one denoted in the table entry) while all others are kept at their default value. The results illustrate that the convergence properties of $\Psi_1$ are rather robust to parameter choices.

\section{Conclusion}
\label{sec:conclusion}
In this paper, we introduced a class of active set aware $\rho$ update rules for ADMM applied to quadratic programming. The proposed rules adapt penalty parameters on a per-constraint basis, using information that is consistent with the emerging active set of the problem. We showed that this mechanism leads to accelerated convergence, and proved that a subset of the proposed rules achieves a convergence rate that can be made arbitrarily small. We also developed a global convergence analysis for $\rho$-adaptive ADMM, covering both the proposed per-constraint updates and standard adaptive schemes from the literature.
The numerical experiments confirm the main behavior predicted by the theoretical analysis. In particular, the proposed update rules lead to substantial improvements in convergence speed on optimal control benchmarks, and their integration into a high-performance QP solver results in competitive and reliable performance on a subset of the Maros--Mészáros benchmark. These results suggest that per-constraint $\rho$ adaptation provides a simple yet effective mechanism for improving the practical performance of ADMM, especially when high solution accuracy is required.

Several directions remain open for future work. These include extending the analysis to problems where the constraint matrix is not full row-rank and where the Hessian is singular. We will also investigate why per-constraint $\rho$ update rules appear to be more reliable than scalar schemes, an observation that was made repeatedly in our numerical evaluation, but for which our current theory does not provide a clear answer.

\bibliographystyle{siamplain}
\bibliography{references}

\end{document}